\documentclass[a4paper]{amsart}

\usepackage{preamble}
\DeclareMathOperator\St{St}
\DeclareMathOperator\Sq{Sq}

\usepackage{todonotes}

\usepackage{tikz}
\usetikzlibrary{arrows.meta}

\newcommand{\ssentry}[3]{%
  \node[inner sep=1.5pt] at (#1,#2) {$#3$};
}

\newcommand{\ssdiff}[5][]{%
  \draw[-{Latex[length=2mm]}, #1,shorten >=7pt,shorten <=7pt] (#2,#3) -- (#4,#5);
}

\begin{document}

\title[Thom's Theorem]{Thom's Theorem on realizability\\
of six-dimensional homology}

\author{Diarmuid Crowley}
\author{Mark Grant}
\author{Markus Upmeier}

\address{School of Mathematics and Statistics,
The University of Melbourne,
Parkville, VIC, 3010,
Australia}

\address{Institute of Mathematics,
Fraser Noble Building,
University of Aberdeen,
Aberdeen AB24 3UE,
UK \vspace{0.25cm}}

\email{dcrowley@unimelb.edu.au}
\email{mark.grant@abdn.ac.uk}
\email{markus.upmeier@abdn.ac.uk}

\date{\today}

\keywords{Realizing homology classes, Thom space, Postnikov decomposition, spin bordism, relative bordism}

\begin{abstract}
It is an often quoted result of Thom that every integral homology class of dimension at most $6$ in a closed oriented manifold is realized by an oriented submanifold.
However, Thom's published proof only establishes this for classes of dimension at most $5$.
To our knowledge, no proof of the $6$-dimensional case has appeared in the literature.
This paper proves the claimed result in dimension $6$ by identifying a secondary obstruction lying outside the stable range and by proving that it vanishes for closed oriented manifolds.
The proof of the latter is based on a new flavour of bordism theory for so-called torsion-spin\textsuperscript{c} manifolds.
\end{abstract}

\maketitle

\section{Introduction}

An integral homology class in a closed oriented manifold is \emph{realized by an embedding}, or simply \emph{embedded}, if it is the image of the fundamental class of a closed oriented embedded submanifold. In his landmark paper \cite{Thom}, Ren\'e Thom gave a homotopy-theoretic criterion for embeddability, which allowed him to use recently obtained results by Cartan, Serre and others to prove a number of results concerning embedded and non-embedded homology classes, and obtain positive and negative results concerning Steenrod's problem of realizability of homology classes by maps of manifolds. The main subject of this paper is the following result.

\begin{thm}[Thom]
\label{thm:Thom}
 Every integral homology class of dimension at most\/ $6$ and of positive codimension in an oriented closed manifold is realized by an embedding. 
\end{thm}

Thom proves this for homology classes of dimension at most $5$ by obstruction theory \cite[Th\'eor\`eme II.27]{Thom}, while the claim for $6$-dimensional classes is made only in a footnote on p.\ 56, where Thom indicates that it can be obtained ``par un calcul plus pouss\'{e}’’. The argument is not carried out there, nor, to our knowledge, elsewhere in the literature.
The depth of the problem is illustrated by a connection with the work of Landweber--Stong~\cite{LandweberStong} more than thirty years later.
An elementary argument (see Corollary~\ref{cor:LS}) shows that Thom's realizability assertion implies the cohomological identity for spin $10$-manifolds in their main theorem.
Their proof involves delicate computations of spin bordism groups of Eilenberg--MacLane spaces just outside the stable range.
Conversely, a generalization of their identity to a larger class of manifolds plays a central role in our proof.

The main objective of this paper is to supply the missing proof of Theorem~\ref{thm:Thom} in dimension $6$. Our argument proceeds in two steps.

First, we identify a secondary obstruction to the embeddability of $6$-dimensional homology classes in $9$- and $10$-manifolds that has not previously appeared in the literature.
Second, we prove that this secondary obstruction vanishes for closed oriented manifolds.
The proof of this involves a new flavour of bordism theory that we call 
\emph{torsion-spin\textsuperscript{c} bordism}, which sits between spin bordism and spin\textsuperscript{c} bordism 
and may be of
independent interest. As input to our proof we use the values of the low-dimensional spin and spin\textsuperscript{c} bordism groups which were not available at the time \cite{Thom} was written.

We now proceed to describe the relevant results of Thom \cite{Thom} and our contributions in more detail. Let $a\in H_{n}(X;\Z)$ be a homology class in a closed oriented manifold $X$ of dimension $n+k$. Thom shows \cite[Th\'eor\`eme II.1]{Thom} that $a$ is embedded if and only if a map $\alpha\colon X\to K(\Z,k)$ representing the Poincar\'e dual $\alpha\in H^k(X;\Z)$ of $a$ admits a lift through a map $u_k\colon M\SO(k)\to K(\Z,k)$ representing the universal Thom class $u_k\in H^k(M\SO(k);\Z)$. For $k=1,2$ the map $u_k$ is a homotopy equivalence, hence in these codimensions $a$ is always embedded. For $k\ge3$, by analyzing the first few stages of the Postnikov tower of $M\SO(k)$, Thom shows that the primary obstruction to embeddability is that $\alpha$ lies in the kernel of the so-called \emph{Steenrod cube} operation
\[
\St^5_3\colon H^{k}(X;\Z)\longrightarrow H^{k+5}(X;\Z)
\]
obtained as the composition of mod $3$ reduction $\rho_3\colon H^k(X;\Z)\to H^k(X;\Z_3)$, the Steenrod power $P^1_3\colon H^k(X;\Z_3)\to H^{k+4}(X;\Z_3)$ and the integral Bockstein homomorphism $\beta_3^\Z\colon H^{k+4}(X;\Z_3)\to H^{k+5}(X;\Z)$. Thom observes \cite[pp.\ 56]{Thom} that for a closed oriented $(k+6)$-manifold $X$ the above Steenrod cube is identically zero, so the primary obstruction to the embeddability of a class $a\in H_6(X;\Z)$ always vanishes. Proofs of this fact supplied by Oscar Randall-Williams and Daniel Bruegmann can be found at \cite{GrantMO}.
For the convenience of the reader, we have reproduced an argument in Proposition~\ref{prop:Brug}.

More generally, if $X$ is a CW-complex, a cohomology class $\alpha\in H^k(X;\Z)$ is said to be \emph{realizable} if there is a map $f\colon X\to M\SO(k)$ satisfying $f^*(u_k)=\alpha$. Below, mod $p$ reductions $\rho_p$ will occasionally be suppressed; in particular we regard Steenrod squares $\Sq^i$ and powers $P^i_p$ as defined on integral cohomology.

\begin{thm}
\label{thm:suggested}
Let\/ $X$ be a CW-complex of dimension\/ $\dim X\le k+6$.
\begin{enumerate}
\item
If\/ $k=1,2$, then every class\/ $\alpha\in H^k(X;\Z)$ is realizable.
\item
If\/ $k=3$, a class\/ $\alpha\in H^3(X;\Z)$ is realizable if and only if there exists a class\/ $\eta\in H^7(X;\Z)$ satisfying
\[
  \rho_3(\eta) = P^1_3(\alpha),
  \qquad
  \Sq^2(\eta) = \Sq^4\Sq^2(\alpha).
\]
\item
If\/ $k=4$, a class\/ $\alpha\in H^4(X;\Z)$ is realizable if and only if there exists a class\/ $\eta\in H^8(X;\Z)$ satisfying
\[
  \rho_3(\eta) = P^1_3(\alpha),
  \qquad
  \Sq^2(\eta) = \alpha\cup\Sq^2(\alpha) + \Sq^4\Sq^2(\alpha).
\]
\item
If\/ $k\ge 5$, a class\/ $\alpha\in H^k(X;\Z)$ is realizable if and only if\/ $\St^5_3(\alpha)=0$.
\end{enumerate}
\end{thm}

The calculations of \cite[Chapitre II]{Thom} essentially establish part (d) for sufficiently large $k$, showing that $\St^5_3(\alpha)$ is the only obstruction to realizability.
The secondary obstructions in parts (b) and (c) are new; their vanishing implies $\St^5_3(\alpha)=0$, but the converse does not hold.
While these obstructions can be nontrivial for CW-complexes, we shall prove that they vanish for closed oriented manifolds.
Theorem~\ref{thm:suggested} is proven in Section~\ref{s:Postnikov} by extending Thom's analysis of the Postnikov tower of $M\SO(k)$ by one stage to determine its second Postnikov invariant.

Let $k=3,4$.
Varying $\eta$ in Theorem~\ref{thm:suggested}(b),(c) subject to the condition $\rho_3(\eta)=P^1_3(\alpha)$ changes $\Sq^2(\eta)$ by an arbitrary class in the image of
\[
 \Sq^2\colon H^{k+4}(X;\Z)\longra H^{k+6}(X;\Z_2).
\]
If this homomorphism is surjective, the second equation can always be satisfied, and $\alpha\in H^k(X;\Z)$ is realizable if and only if $\St^5_3(\alpha)=0$.

To complete the proof of Thom's theorem for $6$-dimensional homology classes, it remains to consider closed connected oriented manifolds $X$ of dimension $k{+}6$, where $k=3,4$, for which the homomorphism $\Sq^2\colon H^{k+4}(X;\Z)\to H^{k+6}(X;\Z_2)\cong \Z_2$ vanishes. By Wu's formula,
\[
 w_2(X)\cup\rho_2(\eta)=\Sq^2(\rho_2(\eta))=0,\qquad \forall y\in H^{k+4}(X;\Z).
\]
By Poincar\'e duality and the Universal Coefficient Theorem, $w_2(X)$ is therefore the mod $2$ reduction of a \emph{torsion} integral class (see \cite[Lemma 1]{Massey}).
An oriented manifold $X$ satisfying this condition will be called \emph{torsion-spin\textsuperscript{c}}.
Recall here that $X$ is spin\textsuperscript{c} if $w_2(X)$ is the reduction of an integral class, and is spin if $w_2(X)=0$. Complex projective spaces are 
spin\textsuperscript{c} but not torsion-spin\textsuperscript{c}, while real projective spaces of dimensions congruent to $1$ mod $4$ are 
torsion-spin\textsuperscript{c} but not spin.

The following vanishing theorem is one of the main results of this paper.
It extends the $10$-dimensional case of a theorem of Landweber--Stong \cite[Corollary 1.2]{LandweberStong} from spin manifolds to torsion-spin\textsuperscript{c} manifolds, 
and 
can be compared with \cite[Theorem 2.2]{CY} of the first author and H.\ Yang, where it is proven for 
spin\textsuperscript{c} manifolds and torsion classes $\alpha \in H^4(X; \Z)$.

\begin{thm}
\label{thm:ObsVanish}
If\/ $X$ is a closed torsion-spin\textsuperscript{c}\/ $10$-manifold and\/ $\alpha\in H^4(X;\Z)$, then
\[
 \Sq^4\Sq^2(\alpha) + \alpha\Sq^2(\alpha)=0.
\]
\end{thm}

This establishes the vanishing of the secondary obstruction for $k=4$.
The case $k=3$ follows by taking products with $S^1$:
if $X$ is a closed torsion-spin\textsuperscript{c} $9$-manifold and $\alpha\in H^3(X;\Z)$, we can apply the theorem to $X\times S^1$ and $\alpha\times \sigma$, where $\sigma\in H^1(S^1;\Z)$ is a generator.
Applying Cartan's formula to Theorem~\ref{thm:ObsVanish} gives $\Sq^4\Sq^2(\alpha)\times \sigma=0$, and hence $\Sq^4\Sq^2(\alpha)=0$.
The secondary obstruction therefore vanishes also for $k=3$, completing the proof of Thom's theorem for $6$-dimensional homology classes.

The proof of Theorem~\ref{thm:ObsVanish} uses the bordism theory $\Omega_*^{\Spin^t}(K)$, whose elements are represented by pairs $(X,\alpha)$, where $X$ is a closed torsion-spin\textsuperscript{c} manifold and $\alpha\colon X\to K$ is a continuous map.
We introduce this theory in Section~\ref{s:bordism}, where we also define the homomorphism
\begin{align*}
\Psi^{\Spin^t}_{10}\colon \Omega_{10}^{\Spin^t}(K(\Z,4))&\longrightarrow\Z_2, &[X,\alpha]&\longmapsto\ban{ \Sq^4\Sq^2(\alpha)+\alpha \Sq^2(\alpha),[X] }.
\end{align*}
By Landweber--Stong \cite[Corollary 1.2]{LandweberStong}, this homomorphism vanishes on the image of $\Omega_{10}^{\Spin}(K(\Z,4))$; we also obtain a self-contained proof of this fact in Section~\ref{s:proofs}.
In particular, $\Psi^{\Spin^t}_{10}$ factors over the relative bordism group $\Omega^{\rm rel}_{10}(K(\Z,4))$ arising from the pair $(\Spin^c,\Spin)$.
We compute this relative bordism group in Section~\ref{s:relbordism} and show in Section~\ref{s:proofs} that the image of the torsion-spin\textsuperscript{c} bordism group in the relative bordism group is trivial, thereby proving Theorem~\ref{thm:ObsVanish}.

\medskip
\noindent\textbf{AI statement:}~~No AI assistance was used in writing this paper.

\section{Preliminaries}

\subsection{Eilenberg--MacLane spaces}
\label{ssec:EM}

Let $K(\pi, k)$ denote the Eilenberg--MacLane space whose only non-trivial homotopy group is $\pi$, in degree $k$. Let
\[
 \iota_k \in H^k(K(\pi, k);\pi)
\]
be its fundamental class.
Cohomology operations $H^k(-;\pi)\to H^m(-;R)$ correspond bijectively to classes in $H^m(K(\pi,k);R)$, by applying them to $\iota_k$.

For a prime $p$, the short exact sequence $0\to \Z \xrightarrow{p} \Z \to \Z_p\to 0$ determines a mod-$p$ reduction $\rho_p$ and an integral Bockstein homomorphism $\beta_p^\Z$. 
These are both cohomology operations, and they fit into a long exact sequence
\[
  \cdots\longra H^k(X;\Z)
  \overset{p}{\longra} H^k(X;\Z)
  \overset{\rho_p}{\longra} H^k(X;\Z_p)
  \overset{\beta_p^\Z}{\longra} H^{k+1}(X;\Z)
  \longra\cdots.
\]
When the coefficient group is clear from the context, we write $x$ in place of $\rho_p(x)$.
Write $\beta_p = \rho_p\circ\beta_p^\Z$ for the Bockstein homomorphism into mod-$p$ cohomology.

The $\Z_p$-cohomology of Eilenberg--MacLane spaces was determined by Serre~\cite{Serr} and Cartan.
The Steenrod squares are cohomology operations
\[
 \Sq^i\colon H^*(-;\Z_2) \longra H^{*+i}(-;\Z_2),\qquad i\ge 0,
\]
satisfying
\begin{align*}
 \Sq^0(x) &= x,\\
 \Sq^k(x) &= x^2 \quad \text{if $k=\operatorname{deg}(x)$},
& \Sq^k(x) &= 0 \quad \text{if $k>\operatorname{deg}(x)$},\\
 \Sq^k(x y) &= \sum\nolimits_{i+j=k} \Sq^i(x)\Sq^j(y).
\end{align*}

A multi-index $I=(i_1,\ldots, i_\ell)\in \N^\ell$ is admissible if $i_j\ge 2i_{j+1}$ for all $1\le j<\ell$, and the excess is $\sum_{j=1}^\ell \bigl(i_j-2i_{j+1}\bigr)$. The empty multi-index is admissible, with length and excess zero. Serre proves that $H^*(K(\Z,k);\Z_2)$ is the free graded commutative algebra over $\Z_2$ generated by
\[
 \Sq^{i_1}\cdots \Sq^{i_\ell}(\iota_k),
\]
where $I=(i_1,\ldots, i_\ell)$ is admissible of excess $<k$ and all $i_j\neq 1$.

There is a similar description of the mod $p$ cohomology of $K(\Z,k)$ for $p$ odd, originally due to Cartan.
Let
\[
 P^i_p \colon H^*(-;\Z_p) \longra H^{*+2i(p-1)}(-;\Z_p),\qquad i\ge 0,
\]
be the reduced $p$-th power operations, which satisfy axioms similar to the Steenrod squares.
Due to the presence of Bocksteins in the mod $p$ Steenrod algebra we must now consider multi-indices of the form $I=(\epsilon_0,i_1,\ldots, \epsilon_{\ell-1}, i_\ell)$ where each $i_j$ is positive and $\epsilon_j\in \{0,1\}$.
Such a multi-index is admissible if $i_j\ge p i_{j+1}+\epsilon_j$ for all $1\le j<\ell$, and the excess is $\sum_{j=1}^\ell
 \bigl(2i_j-2p\,i_{j+1}-\epsilon_j\bigr)$.
Cartan proves that $H^*(K(\Z,k);\Z_p)$ is the free graded commutative algebra over $\Z_p$ generated by
\[
 \beta^{\epsilon_0}P^{i_1}_p\cdots \beta^{\epsilon_{\ell-1}} P^{i_\ell}_p (\iota_k),
\]
where $I=(\epsilon_0,i_1,\ldots, \epsilon_{\ell-1}, i_\ell)$ is admissible of excess $<k$.

\subsection{Thom spaces}

Let $B\SO(k)$ be the classifying space for oriented rank-$k$ vector bundles, and let $M\SO(k)$ be the Thom space of the universal bundle over $B\SO(k)$.
Let $p_i \in H^{4i}(B\SO(k);\Z)$, $e\in H^k(B\SO(k);\Z)$, and $w_i\in H^i(B\SO(k);\Z_2)$ be the universal Pontryagin, Euler, and Stiefel--Whitney classes.
At the prime $2$,
\[
H^*(B\SO(k);\Z_2)\cong \Z_2\bigl[w_2,\ldots , w_k\bigr],
\]
and at primes $p\neq 2$,
\[
H^*(B\SO(k);\Z_p)
 \cong
 \begin{cases}
 \Z_p\bigl[p_1,\ldots , p_m\bigr] & \text{if $k=2m+1$ is odd,}\\ \Z_p\bigl[p_1,\ldots , p_{m-1},e\bigr] & \text{if $k=2m$.}
\end{cases}
\]

Let $u_k \in \tilde H^k(M\SO(k);\Z)$ denote the \emph{universal Thom class} and, for any ring $R$, use the same notation for its image in $\tilde H^k(M\SO(k);R)$.
The Thom isomorphism identifies $\tilde H^*(M\SO(k);R)$ with the free $H^*(B\SO(k);R)$-module generated by $u_k$.
The pullback of $u_k$ along the zero section is the Euler class $e$, whose mod 2 reduction is $w_k$.
The action of the Steenrod squares on $\tilde H^*(M\SO(k);\Z_2)$ is determined by
\begin{equation}
\label{eqn:wu}
\begin{aligned}
 \Sq^i(u_k) &= w_i u_k,\\
 \Sq^i(w_j) &= \sum_{t=0}^i \binom{j+t-i-1}{t} w_{i-t}w_{j+t}.
\end{aligned}
\end{equation}
In particular, $u_k^2 = w_k u_k$.

Recall from \cite{MS} that the $i$-th \emph{Wu class} $\nu_i(X) \in H^i(X;\Z_2)$ of a closed manifold $X$ is characterized by Wu's formula
\[
 \ban{\Sq^i(x),[X]} = \ban{x \nu_i(X), [X]},\qquad \forall x\in H^{\dim X - i}(X;\Z_2).
\]

For $p=3$ we recall from \cite[Theorem 19.7]{MS} only the identity
\begin{equation}\label{eq:powerofu}
 P^1_3(u_k) = \rho_3(p_1 u_k).
\end{equation}
Since $\rho_3(p_1 u_k)$ is the reduction of an integral class, it follows that
\begin{equation}
\label{eq:cubeofuzero}
 \St^5_3(u_k)=\beta_3^\Z P^1_3(u_k)=\beta_3^\Z \rho_3(p_1 u_k)=0.
\end{equation}

\subsection{Postnikov decompositions}
\label{ssec:Postnikov}

Recall that a map $f\colon X\to Y$ between path-connected spaces is said to be an \emph{$k$-equivalence} if the induced map $\pi_i(f)\colon \pi_i(X)\to \pi_i(Y)$ is bijective for $i<k$ and surjective for $i=k$.

Let $Y$ be a path-connected space.
A \emph{Postnikov decomposition} of $Y$ up to degree $N$ is a homotopy commutative diagram
\[
\begin{tikzcd}
   & P_NY\dar\\
   & \vdots\dar\\
   & P_2Y\dar\\
 Y\arrow[r,"f_1"]\arrow[ru,pos=0.7,"f_2"]\arrow[ruuu,pos=0.6,"f_N"] & P_1Y,
\end{tikzcd}
\]
where the maps $f_n\colon Y\to P_nY$ are $(n+1)$-equivalences and $\pi_i(P_nY)=0$ for $i>n$.

Suppose from now on that $Y$ is simply connected.
Then each \emph{Postnikov stage} $P_nY$ can be realized as the total space of a principal fibration
\[
K(\pi_n(Y),n) \xrightarrow{j_n} P_nY \xrightarrow{p_n} P_{n-1}Y
\]
whose classifying map
\[
 k_n\colon P_{n-1}Y \longrightarrow K\bigl(\pi_n(Y),n+1\bigr)
\]
is called the $n$-th \emph{Postnikov invariant}.
Thus, $P_nY$ is the homotopy fiber of $k_n$.
The class corresponding to $k_n$ is denoted $\kappa_n = k_n^*(\iota_n)\in H^{n+1}(P_{n-1}Y;\pi_n(Y))$.

The Serre spectral sequence of the principal fibration yields isomorphisms
\[
p_n^*\colon H^i(P_{n-1}Y;R) \overset{\cong}{\longra} H^i(P_nY;R), \qquad \forall i<n,
\]
and a natural Serre exact sequence
\begin{multline}
\label{eqn:PostnikovUsefulExactSeq}
0\longrightarrow H^n(P_{n-1}Y;R)
\overset{p_n^*}{\longrightarrow} H^n(P_nY;R)
\overset{j_n^*}{\longrightarrow} \Hom(\pi_n(Y),R)\\
\overset{\tau}{\longrightarrow} H^{n+1}(P_{n-1}Y;R)
\xrightarrow{p_n^*} H^{n+1}(P_nY;R),
\end{multline}
where we have identified $H^n(K(\pi_n(Y),n);R)\cong\Hom(\pi_n(Y),R)$, and \emph{the transgression} $\tau$ is defined by
\begin{equation}
\label{eqn:transgression}
 \tau(h)=h_*(\kappa_n), \qquad \forall h\in\Hom(\pi_n(Y),R).
\end{equation}
Since $f_n$ is an $(n+1)$-equivalence, $f_n^*$ is bijective in degree $n$ and injective in degree $n+1$.
Thus, the sequence remains exact if we replace $H^n(P_nY;R)$ and $H^{n+1}(P_nY;R)$ by $H^n(Y;R)$ and $H^{n+1}(Y;R)$.

Let $X$ be a CW-complex. A map $g\colon X\to P_{n-1}Y$ admits a lift along $p_n$ if and only if $g^*(\kappa_n)=0$.
If a lift $\hat g\colon X\to P_nY$ exists, the principal action
\[
 m_n\colon K(\pi_n(Y),n) \times P_nY \longra P_nY
\]
induces a free and transitive action of $H^n(X;\pi_n(Y))$ on the set of homotopy classes of lifts over $g$.
It is important to take this indeterminacy into account when attempting to lift further along the Postnikov tower, as the vanishing of the next Postnikov invariant $\hat g^*(\kappa_{n+1})$ may depend on the choice of lift $\hat g$.

In general, the dependence of the pullback of a class $\xi\in H^m(P_nY;R)$ can be described as follows.
Let $\lambda_\xi\colon H^n(-; \pi_n(Y))\to H^m(-; R)$ be the cohomology operation represented by $j_n^*(\xi)$, and define the \emph{additivity defect}
\[
 \delta_\xi = m_n^*(\xi) - \operatorname{pr}_1^*j_n^*(\xi) - \operatorname{pr}_2^*(\xi) \in H^m( K(\pi_n(Y),n) \times P_nY;R).
\]
If $d\cdot\hat g$ denotes the lift obtained from $\hat g$ by the action of $d\in H^n(X;\pi_n(Y))$, then
\begin{equation}
\label{eqn:change-lift}
 (d\cdot\hat g)^*(\xi) = \hat g^*(\xi) + \lambda_\xi(d) + (d,\hat g)^*(\de_\xi) \in H^m(X;R).
\end{equation}
Since $\delta_\xi$ vanishes when restricted to $K(\pi_n(Y),n)\vee P_nY$, it comes from a class in $\widetilde{H}^m(K(\pi_n(Y),n)\wedge P_n Y; R)$.
In particular, $\delta_\xi=0$ if $P_nY$ is $r$-connected and $m\leq n+r$.

If $\delta_\xi=0$, then $\lambda_\xi$ is an additive cohomology operation, and the possible values of
$\hat g^*(\xi)$ for arbitrary lifts $\hat g$ form the coset $\hat g^*(\xi)+\lambda_\xi( H^n(X;\pi_n(Y)) )$.
In particular, the pullback of $\xi$ can be made to vanish by a suitable choice of lift if and only if its image in $\Coker(\lambda_\xi)$ is zero.

Finally, we recall a classical result that is useful for determining the Postnikov stages in practice.

\begin{lem}[{Thom~\cite[Th\'eor\`eme II.6]{Thom}}]
\label{lem:nequiv}
   Let\/ $f\colon X\to Y$ be a map between simply-connected CW-complexes. Then\/ $f$ is an\/ $n$-equivalence if and only if for every prime\/ $p$ the induced map on mod\/ $p$ cohomology\/ $f^*\colon H^i(Y;\Z_p)\to H^i(X;\Z_p)$ is an isomorphism for\/ $i<n$ and a monomorphism for\/ $i=n$.
\end{lem}

\section{\texorpdfstring{Postnikov towers of $M\SO(k)$ up to degree $k+5$}{Postnikov towers of MSO(k) up to degree k+5}}
\label{s:Postnikov}

In this section, we extend the results of Thom \cite[Chapitre II]{Thom} by determining the Postnikov decomposition of the universal Thom space $M\SO(k)$ up to degree $k+5$.
We may restrict to the case $k\ge 3$, since the Thom spaces $M\SO(1)=K(\Z,1)$ and $M\SO(2)=K(\Z,2)$ are Eilenberg--MacLane spaces, so their Postnikov towers are trivial, and Theorem~\ref{thm:suggested}(a) follows immediately.

We begin in Section~\ref{ssec:PostnikovThomRecap} by recalling Thom's construction of the Postnikov decomposition of $M\SO(k)$ up to degree $k+4$ and introducing the required notation.
The construction of the next Postnikov stage, and the proof of parts (b)--(d) of Theorem~\ref{thm:suggested}, depends on the value of $k$.
In the stable range $k\ge 5$, we follow Thom and present the construction in Section~\ref{ssec:StableRange}.
In the unstable cases $k=3$ and $k=4$, constructed in Sections~\ref{ssec:Range3} and \ref{ssec:Range4}, respectively, we shall encounter a new secondary obstruction.

\subsection{Construction of Postnikov decomposition up to degree \texorpdfstring{$k+4$}{k+4}}
\label{ssec:PostnikovThomRecap}

Let $Z(k)$ be the homotopy fiber of $\St^5_3\colon K(\Z,k)\to K(\Z,k+5)$.
There is then a homotopy fiber sequence
\begin{equation}
\label{eqn:htpyfiberZk}
 K(\Z,k+4) \overset{j}{\longra} Z(k) \overset{p}{\longra} K(\Z,k).
\end{equation}

\begin{lem}[Thom]
$\pi_i(M\SO(k))=0$ for\/ $k<i<k+4$, and\/ $\pi_{k+4}(M\SO(k))\cong\Z$.
\end{lem}

\begin{proof}
For $k\ge 5$, this is \cite[Th\'eor\`eme II.7, II.16]{Thom}.
For $k=3,4$, Thom shows in \cite[\S II.9(iii),(iv)]{Thom} that $Z(k)$ has the same homotopy $(k+5)$-type as $M\SO(k)$.
The long exact sequence of homotopy groups for the homotopy fiber sequence \eqref{eqn:htpyfiberZk} then gives the claimed homotopy groups.
\end{proof}

For all $k\ge 3$ we thus have $P_nM\SO(k)=K(\Z,k)$ for $k\le n\le k+3$ and $f_n=u_k$.
Moreover, Thom identifies the first non-trivial Postnikov invariant as $\St^5_3(\iota_k)$.

\begin{lem}
There is a class\/ $\nu\in H^{k+4}(Z(k);\Z)$ satisfying
\[
 j^*(\nu)=\pm3\iota_{k+4},\qquad \rho_3(\nu)=p^*P^1_3(\iota_k).
\]
If\/ $4\neq k\geq 3$, the class\/ $\nu$ is uniquely determined by these conditions. If\/ $k=4$, any two such classes differ by an integer multiple of\/ $3p^*(\iota_4^2)$.
\end{lem}

\begin{proof}
The Serre exact sequences \eqref{eqn:PostnikovUsefulExactSeq} with coefficients in $\Z$ and $\Z_3$ form a commutative ladder with exact rows and columns:

\noindent
\adjustbox{max width=\textwidth}{%
\begin{tikzcd}
    H^{k+4}(K(\Z,k);\Z) \arrow[d,"\times 3"] \arrow[r,"p^*"] & H^{k+4}(Z(k);\Z) \arrow[r,"j^*"] \arrow[d,"\times 3"] & H^{k+4}(K(\Z,k+4);\Z) \arrow[r,"\tau"] \arrow[d,"\times 3"] & H^{k+5}(K(\Z,k);\Z) \arrow[d,"\times 3"] \\
    H^{k+4}(K(\Z,k);\Z) \arrow[d,"\rho_3"] \arrow[r,"p^*"] & H^{k+4}(Z(k);\Z) \arrow[r,"j^*"] \arrow[d,"\rho_3"] & H^{k+4}(K(\Z,k+4);\Z) \arrow[r,"\tau"] \arrow[d,"\rho_3"] & H^{k+5}(K(\Z,k);\Z) \arrow[d,"\rho_3"] \\
    H^{k+4}(K(\Z,k);\Z_3) \arrow[r,"p^*"] & H^{k+4}(Z(k);\Z_3) \arrow[r,"j^*"]  & H^{k+4}(K(\Z,k+4);\Z_3) \arrow[r,"\tau"] & H^{k+5}(K(\Z,k);\Z_3) 
\end{tikzcd}%
}
By \eqref{eqn:transgression}, $\tau(\iota_{k+4})=\St^5_3(\iota_k)$ in $\Z$-cohomology.
As this class is $3$-torsion, by exactness of the middle row there is a class $\nu\in H^{k+4}(Z(k);\Z)$ such that $j^*(\nu)=3\iota_{k+4}$.
Note that such a class $\nu$ cannot be divisible by $3$; for if we had $\nu=3\sigma$ for some $\sigma\in H^{k+4}(Z(k);\Z)$, then by commutativity of the top middle square and the fact that multiplication by $3$ is injective on $H^{k+4}(K(\Z,k+4);\Z)\cong \Z$, we would have $j^*(\sigma)=\iota_{k+4}$, contradicting $\tau(\iota_{k+4})=\St^5_3\iota_k\neq 0$.
Thus $\rho_3(\nu)$ is nonzero.
As $j^*\rho_3(\nu)=\rho_3(j^*(\nu))=\rho_3(3\iota_{k+4})=0$, the class $\rho_3(\nu)$ is in the image of the map $p^*\colon H^{k+4}(K(\Z,k);\Z_3)\to H^{k+4}(Z(k);\Z_3)$.

If $k\neq 4$, then $H^{k+4}(K(\Z,k);\Z_3) = \Z_3\an{P^1_3(\iota_k)}$, so since $\rho_3(\nu)\neq 0$ we must have $\rho_3(\nu) = \pm p^*P^1_3(\iota_k)$.
By changing the sign of $\nu$ if necessary, we can arrange for $\rho_3(\nu)= p^* P^1_3(\iota_k)$ and $j^*(\nu)=\pm 3\iota_{k+4}$.

If $k=4$, then $H^{k+4}(K(\Z,k);\Z)=\Z\an{\iota_4^2}$ and classes $\nu$ satisfying $j^*(\nu)=3\iota_{k+4}$ are only uniquely determined up to addition of $p^*(\iota_4^2)$.
Let $\nu_0$ be an arbitrary such class.
Since $\rho_3(\nu_0)$ is in the image of $p^*$ and $H^{k+4}(K(\Z,k);\Z_3) = \Z_3^2\an{P^1_3(\iota_k),\rho_3(\iota_4^2)}$, there are $a,b\in\Z_3$ satisfying
\[
 \rho_3(\nu_0) = ap^*P^1_3(\iota_k) + bp^*\rho_3(\iota_4^2).
\]
The class $\nu = \nu_0 + \ell p^*(\iota_4^2)$ for any integer $\ell$ with $\ell\equiv -b\pmod{3}$ then satisfies $\rho_3(\nu) = ap^*P^1_3(\iota_k)$, so $\rho_3(\nu)\neq 0$ implies $a=\pm1$.
Again by changing the sign of $\nu$ if necessary, we can arrange for $\rho_3(\nu)= p^* P^1_3(\iota_k)$ and $j^*(\nu)=\pm 3\iota_{k+4}$.
\end{proof}

\begin{lem}[{cf.~Thom~\cite[p.~47]{Thom}}]
\label{lem:cohZk}
The map
\[
 (p,\nu)\colon Z(k)\longra K(\Z,k)\times K(\Z,k+4)
\]
induces an isomorphism in cohomology with coefficients in\/ $\Z_p$ for all $p\neq 3$.
\end{lem}

\begin{proof}
Since $j^*(\nu)=\pm3\iota_{k+4}$, the homotopy fiber of $(p,\nu)$ is easily seen to be $K(\Z_3,k+3)$, whose $\Z_p$-cohomology vanishes for all $p\neq 3$.
\end{proof}

Let $\varphi_0\colon M\SO(k)\to Z(k)$ be an arbitrary lift of $u_k\colon M\SO(k)\to K(\Z,k)$. Using \eqref{eq:powerofu}, we compute
\[
 \rho_3\varphi_0^*(\nu) = \varphi_0^*p^*P^1_3(\iota_k) = u_k^*P^1_3(\iota_k)
 = P^1_3(u_k) = \rho_3(p_1u_k),
\]
so $\varphi_0^*(\nu) = p_1u_k + 3d$ for some $d\in H^{k+4}(M\SO(k);\Z)$.
If $\varphi$ denotes the lift obtained by modifying the lift $\varphi_0$ by the indeterminacy $\pm d$, then \eqref{eqn:change-lift} gives
\begin{equation}
\label{eqn:varphiNU}
 \varphi^*(\nu) = p_1u_k.
\end{equation}
It is easy to check that the map induced by $\varphi$ in $\Z_p$-cohomology is an isomorphism in degree $<k+5$ and a monomorphism in degree $k+5$, for every prime $p$.
Thus, $\varphi$ is a $(k+5)$-equivalence by Lemma~\ref{lem:nequiv}.
The Postnikov decomposition of $M\SO(k)$ up to degree $k+4$ is therefore
\[
\begin{tikzcd}
 & Z(k)\dar{p}\\
M\SO(k)\arrow[ru,"\varphi"]\rar{u_k} & K(\Z,k)\rar{\St^5_3} & K(\Z,k+5).
\end{tikzcd}
\]

\subsection{Construction in the stable range \texorpdfstring{$k\ge 5$}{k≥5}}
\label{ssec:StableRange}

Let $k\ge 5$.
The homomorphism
\[
 \varphi^*\colon H^{k+5}(Z(k);\Z_2)\to H^{k+5}(M\SO(k);\Z_2)
\]
fails to be surjective, as $w_2w_3u_k$ is not in the image. For this reason Thom considers $Y(k)=Z(k)\times K(\Z_2,k+5)$ and the map $\psi=(\varphi,w_2w_3u_k)\colon M\SO(k)\to Y(k)$. The calculations on pp. 48--49 of \cite{Thom} show that for all primes $p$ the homomorphism $\psi^*\colon H^*(Y(k);\Z_p)\to H^{*}(M\SO(k);\Z_p)$ is an isomorphism for $*<k+6$ and injective for $*=k+6$. Hence the next Postnikov invariant is zero, and the Postnikov decomposition of $M\SO(k)$ up to degree $k+5$ is
\[
\begin{tikzcd}
  & Y(k) \arrow[d]  & \\
  & Z(k) \arrow[d,"p"] \arrow[r,"0"] & K(\Z_2,k+6) \\
 M\SO(k) \arrow[r,"u_k"] \arrow[ur,"\varphi"] \arrow[uur,"\psi"] & K(\Z,k) \arrow[r,"\St^5_3"] & K(\Z,k+5).
 \end{tikzcd}
\]

Any map $\alpha\colon X\to K(\Z,k)$ satisfying $\St^5_3(\alpha)=0$ can  therefore be lifted to $Y(k)$.
Since $\psi$ is a $(k+6)$-equivalence and $\dim X\le k+6$, it follows that $\alpha$ can be lifted along $u_k$ to $M\SO(k)$. This completes the proof of Theorem~\ref{thm:suggested}(d).

\subsection{Construction for \texorpdfstring{$k=3$}{k=3}}
\label{ssec:Range3}

First, we compute the kernel of
\[
 \varphi^*\colon H^9( Z(3);\Z_2) \longra H^9(M\SO(3);\Z_2).
\]
From Lemma~\ref{lem:cohZk} we know that $H^9( Z(3);\Z_2)$ is generated by $\Sq^2(\rho_2\nu)$, $p^*(\rho_2\iota_3^3)$, $p^*\Sq^4\Sq^2\rho_2(\iota_3)$.
Using  $\varphi^*(\rho_2(\nu))=w_2^2 u_3$ from \eqref{eqn:varphiNU}, we compute
\begin{align*}
 \varphi^*(\Sq^2(\nu))&=\Sq^2(w_2^2u_3)=(w_2^3+w_3^2)u_3,\\
 \varphi^*(p^*(\iota_3^3))&=w_3^2u_3,\\
 \varphi^*(p^*\Sq^4\Sq^2(\iota_3))&=\Sq^4 \Sq^2(u_3)= \Sq^4(w_2u_3)=(w_2^3+w_3^2)u_3.
\end{align*}
Thus, the kernel is generated by
 \[
  \kappa_3 = \Sq^2\nu + \Sq^4 \Sq^2 p^*(\iota_3) \in H^9(Z(3);\Z_2).
 \]
Let $Y(3)$ be the homotopy fiber
\[
 Y(3) \longra Z(3) \overset{\kappa_3}{\longra} K(\Z_2,9).
\]
Since $\varphi^*(\kappa_3)=0$ there exists a lift $\psi$ of $\varphi$.
The next lemma proves that $\psi$ is a $9$-equivalence, so $\kappa_3$ is the next Postnikov invariant and
\[
\begin{tikzcd}
  & Y(3) \arrow[d]  & \\
  & Z(3) \arrow[d,"p"] \arrow[r,"\kappa_3"] & K(\Z_2,9) \\
 M\SO(3) \arrow[r,"u_3"] \arrow[ur,"\varphi"] \arrow[uur,"\psi"] & K(\Z,3) \arrow[r,"\St^5_3"] & K(\Z,8)
 \end{tikzcd}
\]
is the Postnikov decomposition of $M\SO(3)$ up to degree $8$.

\begin{lem}
The map\/ $\psi$ is a\/ $9$-equivalence.
\end{lem}

\begin{proof}
Since $\tilde{H}^*(K(\Z_2,8);\Z_p)=0$ for odd primes $p$, the map $H^*(Z(3);\Z_p)\to H^*(Y(3);\Z_p)$ is an isomorphism.
 Hence if $\varphi^*$ is an isomorphism in degrees $<9$ and injective in degree $9$, then the same will be true of $\psi^*$.
 As $\varphi$ is an $8$-equivalence, we already know that $\varphi^*$ is injective in degree $8$.
 As $H^*(M\SO(3);\Z_p)=0$ for $*=8,9$, it follows that $\varphi^*$ is bijective in degree $8$ and will be injective in degree $9$ if and only if $H^9(Z(3);\Z_p)=0$, which is seen to be true using the Serre spectral sequence for $K(\Z,7)\to Z(3)\to K(\Z,3)$.

Next we must check that $\psi^*\colon H^*(Y(3);\Z_2)\to H^*(M\SO(3);\Z_2)$ is an isomorphism for $*<9$ and injective for $*=9$. By analysing the mod $2$ spectral sequence for $K(\Z_2,8)\to Y(3)\to Z(3)$ we find that $H^8(Z(3);\Z_2)\to H^8(Y(3);\Z_2)$ is an isomorphism, while $H^9(Z(3);\Z_2)\to H^9(Y(3);\Z_2)$ is an epimorphism with kernel $\Z_2\langle \kappa_3\rangle$. (The element $\iota_8\in H^8(K(\Z_2,8);\Z_2)$ transgresses to $\kappa_3\neq 0$, while $\Sq^1(\iota_8)\in H^9(K(\Z_2,8);\Z_2)$ transgresses to $\Sq^1(\kappa_3)\neq 0$.)

Since $\varphi^*\colon H^8(Z(3);\Z_2)\to H^8(M\SO(3);\Z_2)$ is the isomorphism $\iota_3 \Sq^2(\iota_3)\mapsto w_2w_3u_3$, it thus follows that $\psi^*$ is an isomorphism in degree $8$. Moreover, $\psi^*$ is injective in degree $9$, since it's induced by $\varphi^*$ after killing the kernel.

Now Lemma~\ref{lem:nequiv} completes the proof.
\end{proof}

The Postnikov decomposition up to degree $8$ yields the following result, which extends Thom's result beyond the stable range.

\begin{cor}
$\pi_8(M\SO(3))\cong\Z_2$
\end{cor}

We can now complete the proof of Theorem~\ref{thm:suggested}(b).

\begin{thm}
\label{thm:Partb}
Let\/ $X$ be a CW-complex of dimension\/ $\dim X\le 9$.
A class\/ $\alpha\in H^3(X;\Z)$ is realizable if and only if there exists a class\/ $\eta\in H^7(X;\Z)$ satisfying
\[
  \rho_3(\eta) = P^1_3(\alpha),
  \qquad
  \Sq^2(\eta) = \Sq^4\Sq^2(\alpha).
\]
\end{thm}

\begin{proof}
The necessity of these conditions can be proven without knowing the Postnikov decomposition; indeed, they hold universally on $M\SO(3)$.

Let $\tilde{\eta}=p_1u_3 \in H^7(M\SO(3);\Z)$. By \eqref{eq:powerofu},
\[
 \rho_3(\tilde{\eta})=\rho_3(p_1 u_3)=P^1_3(u_3).
\]
Moreover, $\rho_2(p_1)=w_2^2$ and \eqref{eqn:wu} gives
\[
 \Sq^2(\tilde{\eta})  = \Sq^2(w_2^2 u_3) 
    = (w_2^3 + w_3^2)u_3 = \Sq^4(w_2u_3) = \Sq^4\Sq^2(u_3)
\]
Suppose $\alpha \in H^3(X;\Z)$ is realizable and let $f\colon X\to M\SO(3)$ be a map with $f^*(u_3)=\alpha$.
By pulling back the previous two equations along $f$ and using  naturality, we find that the class $\eta = f^*(\tilde{\eta})$ satisfies the stated conditions.

We now prove sufficiency using the Postnikov decomposition established above. So suppose that such a $\eta$ exists. Since the map $\psi\colon M\SO(3)\to Y(3)$ is a $9$-equivalence, it suffices to solve the two-stage lifting problem     
 \[
\begin{tikzcd}
  & Y(3) \arrow[d]  & \\
  & Z(3) \arrow[d,"p"] \arrow[r,"\kappa_3"] & K(\Z_2,9) \\
 X \arrow[r,"\alpha"] \arrow[ur, dashed, "\beta", pos=0.6] \arrow[uur,dotted,"\gamma"] & K(\Z,3) \arrow[r,"\St^5_3"] & K(\Z,8)
 \end{tikzcd}
 \]
 The dashed lift exists because $\St^5_3(\alpha)=\beta_3^\Z P^1_3(\alpha)=\beta_3^\Z \rho_3(\eta)=0$. If we can find a lift $\beta\colon X\to Z(3)$ such that $\beta^*(\kappa_3)=0$, then we can lift further to $\gamma\colon X\to Y(3)$ and we are done.
 Let $\beta_0$ be any lift.
 As observed, given any element $d\in H^7(X;\Z)$ we can produce a new lift $\beta$ satisfying $\beta^*(\nu)=\beta_0^*(\nu)\pm 3d$, from which we get
 \[
 \beta^*(\Sq^2(\nu))=\beta_0^*(\Sq^2(\nu))+\Sq^2(d).
 \]
 In particular, we can arrange that $\beta^*(\Sq^2(\nu))=\Sq^2(\eta)$ by taking $d=\eta-\beta_0^*\nu$. For this lift we then have
 \[
 \beta^*(\kappa_3) = \beta^*(\Sq^2(\nu)) + \beta^*(\Sq^4\Sq^2 p^*(\iota_3))= \Sq^2(\eta)+\Sq^4\Sq^2(\alpha) = 0.\qedhere
 \]
\end{proof}

\subsection{Construction for \texorpdfstring{$k=4$}{k=4}}
\label{ssec:Range4}

First, we compute the kernel of
\[
 \varphi^*\colon H^{10}( Z(4);\Z_2) \longra H^{10}(M\SO(4);\Z_2).
\]
From Lemma~\ref{lem:cohZk} we know that $H^{10}( Z(4);\Z_2)$ is generated by $\Sq^2(\nu)$, $\iota_4\Sq^2(\iota_4)$, and $\Sq^4\Sq^2(\iota_4)$. Using  $\varphi^*(\rho_2(\nu))=w_2^2 u_4$ from \eqref{eqn:varphiNU}, we compute
 \begin{align*}
 \varphi^*(\Sq^2(\nu)) &= \Sq^2(w_2^2u_4)= (w_2^3 + w_3^2)u_4,\\
 \varphi^*(\iota_4 \Sq^2(\iota_4)) &= u_4 \Sq^2(u_4) = w_2w_4 u_4,\\
 \varphi^*(\Sq^4\Sq^2(\iota_4)) &= \Sq^4(w_2u_4)= (w_2w_4 + w_3^2 + w_2^3)u_4.
 \end{align*}
 Therefore,
 \[
  \kappa_4 = \Sq^2(\nu) + \iota_4 \Sq^2(\iota_4) + \Sq^4\Sq^2(\iota_4)
 \]
 generates the kernel.
 Let $Y(4)$ be the homotopy fiber
 \[
  Y(4) \longra Z(4) \overset{\kappa_4}{\longra} K(\Z_2,10).
 \]
 Since $\varphi^*(\kappa_4)=0$, there exists a lift $\psi$ of $\varphi$.
 By the next lemma, $\psi$ is a $10$-equivalence, so $\kappa_4$ is the next Postnikov invariant and
\[
\begin{tikzcd}
  & Y(4) \arrow[d]  & \\
  & Z(4) \arrow[d] \arrow[r,"\kappa_4"] & K(\Z_2,10) \\
 M\SO(4) \arrow[r,"u_4"] \arrow[ur,"\varphi"] \arrow[uur,"\psi"] & K(\Z,4) \arrow[r,"\St^5_3"] & K(\Z,9)
 \end{tikzcd}
\]
is the Postnikov decomposition of $M\SO(4)$ up to degree $9$.

\begin{lem}
The map\/ $\psi$ is a\/ $10$-equivalence.
\end{lem}

\begin{proof}
Again $H^*(Z(4);\Z_p)\to H^*(Y(4);\Z_p)$ is an isomorphism for odd primes $p$, and we must check that $\varphi^*\colon H^*(Z(4);\Z_p)\to H^*(M\SO(4);\Z_p)$ is an isomorphism for $*<10$ and injective for $*=10$.
As
\[
 H^*(M\SO(4);\Z_p)\cong H^{*-4}(B\SO(4);\Z_p)\cong \Z_p[p_1,e]
\]
we get that $H^*(M\SO(4);\Z_p)=0$ for $*=9,10$, so we only need check that $H^{10}(Z(4);\Z_p)=0$. Again this is an easy consequence of the Serre spectral sequence and Cartan's description of $H^*(K(\Z,n);\Z_p)$.

Next we must check that $\psi^*\colon H^*(Y(4);\Z_2)\to H^*(M\SO(4);\Z_2)$ is an isomorphism for $*<10$ and injective for $*=10$. Analysing the spectral sequence of $Y(4)\to Z(4)$ quickly gives that $H^9(Z(4);\Z_2)\to H^9(Y(4);\Z_2)$ is an isomorphism and $H^{10}(Z(4);\Z_2)\to H^{10}(Y(4);\Z_2)$ is an epimorphism with kernel $\Z_2\langle \kappa_4 \rangle$. But $H^9(Z(4);\Z_2)\cong H^9(K(\Z,8)\times K(\Z,4);\Z_2)$ and $H^9(M\SO(4);\Z_2)$ are both $0$, and $\psi^*\colon H^{10}(Y(4);\Z_2)\to H^{10}(M\SO(4);\Z_2)$ is injective since it's induced by $\varphi^*$ after killing the kernel.
\end{proof}

The Postnikov decomposition up to degree $9$ yields the following result, which extends Thom's result beyond the stable range.

\begin{cor}
    $\pi_9(M\SO(4))\cong \Z_2$.
\end{cor}

We can now complete the proof of Theorem~\ref{thm:suggested}(c).

\begin{thm}\label{cor:6in10suff}
Let\/ $X$ be a CW-complex of dimension\/ $\dim X\le 10$.
A class\/ $\alpha\in H^4(X;\Z)$ is realizable if and only if there exists a class\/ $\eta\in H^8(X;\Z)$ satisfying
\[
  \rho_3(\eta) = P^1_3(\alpha),
  \qquad
  \Sq^2(\eta) = \alpha\cup\Sq^2(\alpha) + \Sq^4\Sq^2(\alpha).
\]
\end{thm}

\begin{proof}
The necessity of these conditions can again be proven without knowing the Postnikov decomposition; they hold universally on $M\SO(4)$: the element $\tilde{\eta} = p_1u_4\in H^8(M\SO(4);\Z)$ satisfies
\[
 \rho_3(\tilde{\eta})=P^1_3(u_4)
 \quad\mbox{and}\quad
 \Sq^2(\tilde{\eta}) = \Sq^2(w_2^2u_4)=(w_2^3 + w_3^2)u_4,
\]
while
\begin{align*}
 u_4 \Sq^2(u_4) &= w_2w_4u_4,\\
 \Sq^4\Sq^2(u_4) &= \Sq^4(w_2u_4)=(w_2^3 + w_2w_4 + w_3^2)u_4.
\end{align*}
Suppose $\alpha$ is realizable, and let $f\colon X\to M\SO(4)$ be a map such that $f^*(u_4)=\alpha$.
By naturality, the element $\eta = f^*(\tilde{\eta})$ satisfies the stated conditions.

To prove sufficiency, suppose such a $\eta\in H^8(X;\Z)$ exists. Since the map $\psi\colon M\SO(4)\to Y(4)$ is a $10$-equivalence, to prove $\alpha$ is realizable, it suffices to solve the two-stage lifting problem     
 \[
\begin{tikzcd}
  & Y(4) \arrow[d]  & \\
  & Z(4) \arrow[d] \arrow[r,"\kappa_4"] & K(\Z_2,10) \\
 X \arrow[r,"\alpha"] \arrow[ur, dashed, "\beta"] \arrow[uur,dotted,"\gamma"] & K(\Z,4) \arrow[r,"\St^5_3"] & K(\Z,9)
 \end{tikzcd}
 \]
The dashed lift exists since $\St^5_3(\alpha)=\beta_3^\Z P^1_3(\alpha)=\beta_3^\Z\rho_3(\eta)=0$.
If we can find a lift $\beta\colon X\to Z(4)$ such that $\beta^*(\kappa_4)=0$, then this $\beta$ will lift to $\gamma\colon X\to Y(4)$ and we are done. 
As in the proof of Theorem~\ref{thm:Partb}, we can find a lift $\beta\colon X\to Z(4)$ satisfying $\beta^*(\Sq^2(\nu))=\Sq^2(\eta)$. Then for this lift we have
 \begin{align*}
 \beta^*(\kappa_4) & = \beta^*(\Sq^2(\nu)) + \beta^*(\iota_4\Sq^2(\iota_4))+\beta^*(\Sq^4\Sq^2(\iota_4))\\
 & = \Sq^2(\eta)+\alpha \Sq^2(\alpha) + \Sq^4\Sq^2(\alpha) = 0.\qedhere
 \end{align*}
\end{proof}

The necessity part of Theorem~\ref{cor:6in10suff} shows that Thom's realisability assertion already entails the cohomological identity that motivated Landweber and
Stong's investigation of spin manifolds~\cite{LandweberStong}.

\begin{cor}
\label{cor:LS}
Let\/ $X$ be a closed spin\/ $10$-manifold and\/ $\alpha\in H^{4}(X;\Z)$.
Assume that\/ $\alpha$ is realisable.
Then
\[
 \Sq^4\Sq^2(\alpha) + \alpha\cup \Sq^2(\alpha) = 0.
\]
\end{cor}

\begin{proof}
By the necessity part of Theorem~\ref{cor:6in10suff}, the left-hand side equals $\Sq^2(\eta)$ for some $\eta\in H^8(X;\Z)$.
By Wu's formula, $\Sq^2(\eta)=\eta\cup w_2(X)=0$.
\end{proof}

For completeness, we include an argument that the primary obstruction always vanishes in an oriented manifold. This argument was pointed out to us by Daniel Bruegmann at \cite{GrantMO}, and we thank him for allowing us to reproduce it here.

\begin{prop}
\label{prop:Brug}
Let\/ $X$ be a closed oriented\/ $n$-manifold. Then
\[
\St^5_3(\alpha)=0
\]
for all\/ $\alpha\in H^{n-6}(X;\Z)$.
\end{prop}

\begin{proof}
Recall that $\St^5_3=\beta_3\circ P^1_3\circ \rho_3$.
By the non-degeneracy of the linking pairing, for $\eta\in H^k(X;\Z/3)$ we have $\beta_3(\eta)=0$ if and only if
\[
\an{\eta,t}=0,\qquad \forall t\in H_k(X;\Z)_{\rm torsion}
\]
Apply this with $\eta=P^1_3(\rho_3(\alpha))\in H^{n-2}(X;\Z/3)$.
Let $t\in H_{n-2}(X;\Z)$ be torsion, and let $\tau\in H^2(X;\Z)$ be its Poincar\'e dual, also a torsion class.
It is then enough to show $P^1_3(\alpha)\cup \tau=0$.
By the Cartan formula, the identity $P^1_3(\tau)=\tau^3$, and the mod-3 Wu formula into top degree,
\begin{align*}
P^1_3(\alpha) \cup \tau
 &=P^1_3(\alpha \cup \tau)-\alpha\cup P^1_3(\tau)\\
 &=\rho_3\Bigl(p_1(TX)\cup\alpha\cup\tau -\alpha\cup\tau^3\Bigr)
\end{align*}
Since $\tau$ is torsion, $p_1(TX)\cup\alpha\cup\tau-\alpha\cup\tau^3$ is a torsion class in the torsion-free group $H^n(X;\Z)$, hence vanishes.
\end{proof}

\section{Bordism-theoretic interpretation}\label{s:bordism}


Let $X$ be a closed oriented $n$-manifold such that 
$\Sq^2 \circ \, \rho_2$ vanishes on $H^{n-2}(X; \Z)$.
Since $v_2(X)$, the second Wu class of $X$, is equal to $w_2(X)$, the second Stiefel--Whitney class of $X$, 
Wu's formula gives
\[
 w_2(X)\cup\rho_2(\eta)=\Sq^2(\rho_2(\eta))=0,\qquad \forall \eta \in H^{n-2}(X;\Z).
\]
Using Poincar\'e duality and the Universal Coefficient Theorem, we deduce that $w_2(X)$ is the mod $2$ reduction of a \emph{torsion} integral class (see \cite[Lemma 1]{Massey}).
This leads us to the following definition.

\begin{dfn}
A torsion-spin\textsuperscript{c} structure on an oriented manifold $X$ is a spin\textsuperscript{c} structure on $X$ 
together with a trivialization of some tensor power $L^{\otimes k}$, $k\geq 1$, of 
the determinant line bundle $L$ of the 
spin\textsuperscript{c} structure.

In particular, since $\rho_2(c_1(L))=w_2(X)$, an oriented manifold $X$ admits a torsion-spin\textsuperscript{c} structure if and only if $w_2(X)=\rho_2(c)$ for some torsion class $c\in H^2(X;\Z)$.
\end{dfn}

Clearly, torsion-spin\textsuperscript{c} manifolds are spin\textsuperscript{c} manifolds, and spin manifolds are torsion-spin\textsuperscript{c}. Note that the condition that $w_2(X)$ is the reduction of torsion class can be expressed in terms of Bocksteins as follows. A class $c\in H^2(X;\Z)$ is torsion if and only if it lies in the image of the Bockstein $\beta_{\Q/\Z}\colon H^1(X;\Q/\Z)\to H^2(X;\Z)$ associated to the middle row in the following diagram of short exact coefficient sequences with exact columns:
\[
\begin{tikzcd}
 & 0 \arrow[d] & 0 \arrow[d] & & \\
0 \arrow[r] & \Z \arrow[d,"\times2"] \arrow[r, equal] & \Z \arrow[d,"\times 2"] \arrow[r] & 0 \arrow[d] & \\ 
0 \arrow[r] & \Z \arrow[r] \arrow[d,"\rho_2"] & \Q \arrow[r] \arrow[d] & \Q/\Z \arrow[r] \arrow[d, equal] & 0 \\
0 \arrow[r] & \Z_2 \arrow[r,"\iota"] \arrow[d]& \Q/2\Z \arrow[r] \arrow[d]& \Q/\Z \arrow[r] \arrow[d]& 0 \\
 & 0 & 0 & 0 &    
\end{tikzcd}
\]
Chasing the diagram, we see that $w_2(X)$ is the reduction of a torsion class if and only if it lies in the image of the Bockstein $H^1(X;\Q/\Z)\to H^2(X;\Z_2)$ associated to the bottom row, or equivalently it lies in the kernel of the coefficient homomorphism $\iota_*\colon H^2(X;\Z_2)\to H^2(X;\Q/2\Z)$. Consequently, an oriented manifold $X$ is torsion-spin\textsuperscript{c} if and only if the classifying map $X\to B\SO$ of its stable tangent bundle lifts to the homotopy fibre $B\Spin^t\to B\SO$ of the composition
\[
\begin{tikzcd}
    B\SO \arrow[r,"w_2"] & K(\Z_2,2) \arrow[r,"\iota"] & K(\Q/2\Z,2).
\end{tikzcd}
\]
This shows that the condition of being torsion-spin\textsuperscript{c} defines a tangential structure 
$(B\Spin^t,\beta_{\Spin^t})$ which factors through the tangential structure $(BSO, \beta_{SO})$, in the sense of \cite[Section 2.1.1]{JoUp}. 
More explicitly, let $\U(1)_\Q\leq \U(1)$ be the group of roots of unity. (Note that the exponential map $\exp(\pi i -)\colon \R\to \U(1)$ restricts to an isomorphism $\Q/2\Z\to \U(1)_\Q$.) Let $\rho\colon \Spin(n)\to \SO(n)$ be the double cover, with kernel $\{1,\epsilon\}$. We then define 
\[
\Spin^t(n) = \frac{\Spin(n)\times \U(1)_\Q}{N},
\]
where $N=\{(1,1),(\epsilon,-1)\}\lhd \Spin(n)\times \U(1)_\Q$ is normal since $\epsilon$ is central in $\Spin(n)$. Then $B\Spin^t=\colim_{n\to\infty} 
B\Spin^t(n)$.

The above makes it clear that there are inclusions
\[
\begin{tikzcd}
    \Spin(n) \arrow[r, hook] & \Spin^t(n) \arrow[r, hook] & \Spin^c(n) = \dfrac{\Spin(n)\times \U(1)}{N}
\end{tikzcd}
\]
for every $n$, so that $(B\Spin, \beta_\Spin)$ factors through $(B\Spin^t, \beta_{\Spin^t})$, which factors through $(B\Spin^c, \beta_{\Spin^c})$.

For each tangential structure,
$(B\Spin, \beta_\Spin), (B\Spin^t, \beta_{\Spin^t})$
or $(B\Spin^c, \beta_{\Spin^c})$,
there is a bordism theory $\Omega_*^{\bs B}(-)$ and reduced bordism theory $\widetilde\Omega_*^{\bs B}(-)$ defined as in \cite[Section 2.1.2]{JoUp}. Given a pointed space $(K,k_0)$ and integer $n$ there is a split short exact sequence
\[
\begin{tikzcd}
    0 \arrow[r] & \Omega^{\bs B}_n(\{k_0\}) \arrow[r]  & \Omega^{\bs B}_n(K) \arrow[r] & \widetilde\Omega^{\bs B}_n(K) \arrow[r] & 0.
\end{tikzcd}
\]

Since all of these tangential structures $\bs B$ factor through $\bs \SO$, each bordism theory admits a natural transformation, variously called a \emph{Thom} or \emph{Hurewicz homomorphism}, to integral homology, which for a space $K$ and integer $n$ is of the form
\[
 \mu^{\bs B}\colon \Omega_n^{\bs B}( K ) \longra  H_n(K;\Z),\qquad
 [X\xrightarrow{\alpha} K] \longmapsto \alpha_*[X].
\]
For a pointed space $(K,k_0)$ and $n>0$ this determines and is determined by the corresponding reduced Hurewicz map 
\[
\widetilde\mu^{\bs B}\colon \widetilde\Omega_n^{\bs B}( K ) \longra  \widetilde{H}_n(K;\Z),\qquad
 [X\xrightarrow{\alpha} K] \longmapsto \alpha_*[X].
\]
 By considering the induced natural transformation of Atiyah--Hirzebruch spectral sequences, one finds that $\widetilde{\mu}^{\bs B}$ coincides with the edge homomorphism
\[
 \widetilde\Omega_n^{\bs B}( K ) \twoheadrightarrow E^\infty_{n,0} \subset E^2_{n,0} = \widetilde H_n(K ; \Omega_0^{\bs B}) \cong \widetilde H_n(K ; \Z)
\]
of the Atiyah--Hirzebruch spectral sequence
\[
 \widetilde H_p( K ; \Omega_q^{\bs B}) \Longrightarrow \widetilde\Omega_{p+q}^{\bs B}( K ).
\]

We now specialize to $K=K(\Z,k)$, and observe that an $n$-dimensional $\bs B$-manifold $X$ with a cohomology class $\alpha\in H^k(X;\Z)$ gives rise to an element
\[
 [X\xrightarrow{\alpha} K(\Z,k)]\in \widetilde\Omega^{\bs B}_n(K(\Z,k)).
\]
Given a mod $2$ cohomology class $\gamma\in H^n(K(\Z,k);\Z_2)$, we can evaluate $\gamma$ on the Hurewicz image $\alpha_*[X]\in H_n(K(\Z,k);\Z)$ of $[X\xrightarrow{\alpha} K(\Z,k)]$ to obtain an element
\[
\ban{\gamma,\alpha_*[X]} = \ban{ \alpha^*\gamma,[X]} \in \Z_2.
\]
In particular, by pairing with the cohomology class 
$\iota_4\Sq^2(\iota_4)+\Sq^4\Sq^2(\iota_4)\in H^{10}(K(\Z,4);\Z_2)$, we obtain a homomorphism
\begin{align*}
\Psi^{\bs B}_{10}\colon \widetilde\Omega_{10}^{\bs B}(K(\Z,4))&\longra \Z_2, &[X\xrightarrow{\alpha} K(\Z,4)]&\longmapsto \ban{\alpha \Sq^2(\alpha)+\Sq^4\Sq^2(\alpha),[X]}.
\end{align*}

Theorem~\ref{thm:ObsVanish} is then equivalent to the vanishing of
\[
 \Psi^{\Spin^t}_{10}\colon \widetilde\Omega^{\Spin^t}_{10}(K(\Z,4))\longra \Z_2.
\]

\section{Relative bordism theory}\label{s:relbordism}

The proof of Theorem~\ref{thm:ObsVanish} will occupy the next two sections and uses relative bordism theory, which we recall briefly before giving an overview of the proof.

\subsection{Background on relative bordism theory}
Suppose that the tangential structure $\bs B=(B,\beta_B)$ factors through the tangential structure $\bs B'=(B',\beta_{B'})$, in the sense that we have a map $\Pi^{B'}_B\colon B\to B'$ and a homotopy $\beta_{B'}\circ \Pi^{B'}_B\implies \beta_B$. Then given a $\bs B$-structure $\gamma_X \colon X\to B$ on a manifold $X$ we get an induced $\bs B'$-structure $\Pi^{B'}_B\circ\gamma_X\colon X\to B'$. We denote the induced natural transformation of reduced bordism theories also by
\[
\Pi^{B'}_B \colon \widetilde\Omega_*^{\bs B}(K)\longra \widetilde\Omega^{\bs B'}_*(K).
\]
Often $\Pi^{B'}_B\colon B\hookrightarrow B'$ is the inclusion of a subgroup, and this map corresponds to forgetting some structure on the tangent bundle.

Furthermore, there is a \emph{relative bordism theory} $\widetilde\Omega^{(\bs B', \bs B)}_*(K)$ which fits into a long exact sequence
\begin{equation}
\label{eq:les}
\begin{tikzcd}[column sep=4ex]
    \cdots \arrow[r] & \widetilde\Omega_n^{\bs B}(K) \arrow[r,"\Pi^{B'}_B"] &\widetilde\Omega_n^{\bs B'}(K) \arrow[r] &\widetilde\Omega_n^{(\bs B',\bs B)}(K) \arrow[r] & \widetilde\Omega_{n-1}^{\bs B}(K) \arrow[r] & \cdots
\end{tikzcd}
\end{equation}
The geometric definition of $\widetilde\Omega_n^{(\bs B',\bs B)}(K) $ is based on the notion of a $(\bs B',\bs B)$-structure on a compact manifold with boundary $X$, which consists of a $\bs B'$-structure $\gamma_X\colon X\to B'$ on $X$, a $\bs B$-structure $\gamma_{\partial X}\colon \partial X\to B$ on the boundary, and an isomorphism of $\bs B'$-structures between $\Pi^{B'}_B\circ \gamma_{\partial X} $ and the restriction $\gamma_X|_{\partial X}$. 
Elements of $\widetilde\Omega_n^{(\bs B',\bs B)}(K)$ are bordism classes $[X,f]$ of pairs $(X,f)$ where $X$ is a compact $n$-manifold with $(\bs B',\bs B)$-structure and $f\colon X\to K$ is a map which sends $\partial X$ to the base point $k_0\in K$. For further details we refer the reader to \cite{CF,Stong,Mitchell}.  

Homotopically, $\widetilde\Omega_n^{(\bs B',\bs B)}(K)$ is the reduced generalised homology theory represented by the cofibre $M\bs B'/M\bs B$ of the map of Thom spectra $M\Pi^{B'}_B\colon M\bs B\to M\bs B'$ induced by $\Pi^{B'}_B$. In particular, there is an Atiyah--Hirzebruch spectral sequence for relative bordism
\[
\widetilde{H}_p(K;\Omega^{(\bs B',\bs B)}_q) \implies \widetilde\Omega^{(\bs B',\bs B)}_{p+q}(K)
\]
where $\Omega^{(\bs B',\bs B)}_*=\Omega^{(\bs B',\bs B)}_*(*)=\widetilde\Omega^{(\bs B',\bs B)}_*(S^0)$ is the graded coefficient ring of the theory.

Of primary interest to us will be the relative bordism theory
\[
\widetilde\Omega^{\rm rel}_*(K)\coloneqq \widetilde\Omega^{(\Spin^c,\, \Spin)}_*(K).
\]
Recall that a spin\textsuperscript{c} manifold $X$ admits a determinant (complex) line bundle $L\to X$, classified by the Chern class $c_1=c_1(L)\in H^2(X;\Z)$ of the spin\textsuperscript{c} structure, which satisfies $\rho_2(c_1)=w_2(X)$. Classes in $\widetilde\Omega_n^{\rm rel}(K)$ are represented geometrically by pairs $(X,f)$ consisting of a compact $n$-dimensional $\Spin^c$ manifold $X$ with boundary, a continuous map $f\colon X\to K$ sending $\partial X$ to the base point, and a trivialization of the determinant line bundle $L|_{\partial X}$ over the boundary.

We now outline our proof strategy for Theorem~\ref{thm:ObsVanish}.
We can factor $\Psi^{\Spin^t}_{10}$ as $\Psi^{\Spin^t}_{10}=\Psi^{\Spin^c}_{10}\circ \rho$, where $\rho\colon \widetilde\Omega_{10}^{\Spin^t}(K(\Z,4))\to \widetilde\Omega_{10}^{\Spin^c}(K(\Z,4))$ is a forgetful map, and there is a commutative diagram
\[
\begin{tikzcd}
 & \widetilde\Omega_{10}^{\Spin^t}(K(\Z,4))\arrow[d,"\rho"] \arrow[dr] \\
 \widetilde\Omega_{10}^{\Spin}(K(\Z,4))\arrow[r]\arrow[dr,"\Psi^\Spin_{10}"'] & \widetilde\Omega_{10}^{\Spin^c}(K(\Z,4))\arrow[r]\arrow[d,"\Psi^{\Spin^c}"] & \widetilde\Omega_{10}^{\rm rel}(K(\Z,4)).\\
 & \Z_2 &&
\end{tikzcd}
\]
We show that $\Psi^\Spin_{10}$ is zero (in fact, this is already known by Landweber--Stong \cite[Corollary 1.2]{LandweberStong}), and that the image of $\widetilde\Omega_{10}^{\Spin^t}(K(\Z,4))$ in $\widetilde\Omega_{10}^{\rm rel}(K(\Z,4))$ is zero. The proof is then completed by a simple diagram chase, using exactness of the row.

Our aim for the remainder of this section is to compute $\widetilde\Omega^{\rm rel}_{10}(K(\Z,4))$ using characteristic numbers.
The result is stated in Proposition~\ref{prop:Phi10} below.


\subsection{Divisibility properties for spin\textsuperscript{c} manifolds}

Characteristic classes for spin\textsuperscript{c} bundles can be understood via the fiber sequence
\[
\begin{tikzcd}
    K(\Z,2) \arrow[r] & B\Spin^c(n) \arrow[r] & B\SO(n) \arrow[r,"\beta w_2"] & K(\Z,3).
\end{tikzcd}
\]
We recall some standard facts \cite{Duan, HHLZ}. Given a spin\textsuperscript{c} manifold $X$, as well as the Chern class $c_1\in H^2(X;\Z)$ of the spin\textsuperscript{c} structure there is a class
\[
 q_1\in H^4(X;\Z)
\]
satisfying $2q_1 = p_1(X) - c_1^2$, where $p_1(X)$ is the Pontryagin class of the tangent bundle of $X$. The existence of such a class follows from the fact that $\rho_2(p_1(X))=w_2(X)^2=\rho_2(c_1^2)$. Moreover, this class satisfies
\[
 \rho_2(q_1) = w_4(X).
\]
Observe that $\rho_2(c_1 q_1) = w_2(X)w_4(X)$, which for a spin\textsuperscript{c} manifold $X$ equals the Wu class $v_6(X)\in H^6(X;\Z_2)$. This Wu class vanishes if  the dimension of $X$ is at most $11$, in which case we conclude that \emph{$c_1q_1$ is even}. In fact, in dimension six the following stronger statement holds.

\begin{lem}
For each\/ $6$-dimensional\/ spin\textsuperscript{c} manifold\/ $X$ one has the divisibilities
\[
 \langle c_1^3, [X] \rangle \in 2\Z,
 \qquad
 \langle c_1q_1, [X]\rangle \in 24\Z.
\]
These characteristic numbers determine an isomorphism 
\begin{equation}
\label{eqn:Omega6ISO}
 \Omega_6^{\Spin^c} \to \Z\oplus\Z,
 \quad
 [X] \longmapsto \Bigl( \frac12\langle c_1^3,[X]\rangle, \frac{1}{24}\langle c_1q_1,[X]\rangle \Bigr).
\end{equation}
\end{lem}

\begin{proof}
Since $X$ is oriented, $v_2=w_2$ for the Wu class. Hence
\begin{align*}
 \langle w_2^3,[X]\rangle &= \langle v_2 w_2^2, [X]\rangle\\
 &= \langle \Sq^2(w_2^2),[X] \rangle\\
 &= 0.
\end{align*}
As $c_1\bmod 2 = w_2$, it follows that $\langle c_1^3,[X]\rangle$ is even.

Next, by the Atiyah--Singer index formula,
\begin{align*}
 \bigl\langle \widehat A(TX) e^{c_1/2}, [X] \bigr\rangle &= \left\langle \Bigl(1-\frac{1}{24}p_1\Bigr) \Bigl(1 + \frac{c_1}{2} + \frac{c_1^2}{8} + \frac{c_1^3}{48}\Bigr) ,[X] \right\rangle\\
 &= -\frac{1}{24} \langle c_1q_1,[X]\rangle
\end{align*}
is an integer, proving the second divisibility claim.

According to \cite{ABP}, $\Omega_6^{\Spin^c}\cong \Z\oplus\Z$. One checks that explicit generators map under \eqref{eqn:Omega6ISO} to an integral basis of $\Z \oplus \Z$.
\end{proof}

\begin{prop}
\label{prop:CoeffRelBord}
For the coefficients\/ $\Omega_*^{\rm rel}\coloneqq \widetilde\Omega^{(\Spin^c,\Spin)}_*(S^0)$ we have
\begin{center}
\begin{tabular}{c|c|c|c|c|c}
 $n$ & $0,1,5,7$ & $2$ & $3$ & $4$ & $6$\\\hline
 $\Omega_n^{\rm rel}$  & $0$ & $\Z$ & $\Z_2$ & $\Z\oplus\Z_2$ & $\Z\oplus\Z$
\end{tabular}
\end{center}
\end{prop}

\begin{proof}
By taking $K=S^0$ in the long exact sequence \eqref{eq:les} and using $$\widetilde\Omega^{\Spin}_*(S^0)=\Omega_*^{\Spin} = \Z,\Z_2,\Z_2,0,\Z,0,0,0,\ldots,$$  $$\widetilde\Omega^{\Spin^c}_*(S^0)=\Omega_*^{\Spin^c} = \Z, 0, \Z,0,\Z^2,0,\Z^2,0,\ldots,$$ we easily find 
\begin{align*}
 \Omega_6^{\Spin^c} &\cong\Z\oplus\Z  \overset{\cong}{\longra} \Omega_6^{\rm rel},\\
 \Omega_3^{\rm rel} &\cong \Omega_2^{\Spin}\cong \Z_2,\\
\Omega_7^{\rm rel} &= \Omega_1^{\rm rel} = \Omega_0^{\rm rel} = 0.
\end{align*}
There is a short exact sequence
\[
\begin{tikzcd}
 0\rar & \Omega_2^{\Spin^c}\cong\Z \rar & \Omega_2^{\rm rel}\rar & \Omega_1^{\Spin}\cong\Z_2 \rar & 0.
\end{tikzcd}
\]
Recall that $\Omega_2^{\Spin^c}\cong\Z$ via $\frac12 c_1$, generated by $\C P^1$ with its complex tangent line bundle. This is bordant to the disjoint union of $2$ copies of the disk $D^2$ endowed with a (trivial) determinant line bundle $L$ with a particular trivialisation $L|_{S^1}\stackrel{\cong}{\to}S^1\times \C$ on the boundary. For this $(\Spin^c,\Spin)$-structure on $D^2$ we therefore have $2[D^2]=[\C P^1]\in \Omega_2^{\rm rel}$. Hence the sequence does not split, and $\Omega_2^{\rm rel}\cong \Z$.

Further, there is an exact sequence
\[
\begin{tikzcd}
 0\rar & \Omega_5^{\rm rel} \rar & \Omega_4^{\Spin}\cong\Z \arrow[r,"\rho"] & \Omega_4^{\Spin^c}\cong\Z^2\rar & \Omega_4^{\rm rel} \rar & 0.
\end{tikzcd}
\]
Since $\Omega_4^{\Spin^c}\cong\Z^2$ via $\Bigl(\frac18(c_1^2-\sigma),\sigma\Bigr)$ and $\Omega_4^{\Spin}$ is generated by the bordism class of the K3-surface, which has $c_1=0$ and $\sigma=-16$, the map $\rho$ is injective, and we get $\Omega_5^{\rm rel}=0$ and $\Omega_4^{\rm rel}\cong\Z\oplus\Z_2$. 
\end{proof}

\subsection{Computation of \texorpdfstring{$\widetilde\Omega^{\rm rel}_{10}(K(\Z,4))$}{Ω̃₁₀ʳᵉˡ(K(ℤ,4))}}
\label{subsec:rel10}

We have the following table of (co)homology groups of $K(\Z,4)$:
\begin{equation}
\begin{aligned}
&\begin{tabular}{c|ccccccccccc}
$n$ & 
$0,1,2,3,5,7,9$ &  $4$  & $6$  & $8$ & $10$ \\
\hline
$\ti H_n(K(\Z,4),\Z)$ & 
$0$ &  $\Z$ & $\Z_2$ & $\Z\op\Z_3$ & $\Z_2$
\end{tabular}
\\
&\begin{tabular}{c|cccccccccccc}
$n$ & 
$0,1,2,3,5,6,10$ & $4$ & $7$ &  $8$ & $9$   \\
\hline
$\ti H^n(K(\Z,4),\Z)$ & 
$0$ &  $\Z$ & $\Z_2$  & $\Z$ & $\Z_3$ 
\end{tabular}
\\
&\begin{tabular}{c|ccccccccccc}
$n$ & 
$0,1,2,3,5,9$ & $4$ & $6$ & $7$ & $8$ & $10$ \\
\hline
$\ti H_n(K(\Z,4),\Z_2)$& 
$0$ & $\Z_2$ & $\Z_2$ & $\Z_2$ & $\Z_2$ & $\Z_2$ \end{tabular}
\\
&\begin{tabular}{c|ccccccccccc}
$n$ & 
$0,1,2,3,5,9$ & $4$ & $6$ & $7$ & $8$ & $10$ \\
\hline
$\ti H^n(K(\Z,4),\Z_2)$ & 
$0$ &  $\Z_2$ & $\Z_2$ & $\Z_2$ & $Z_2$ & $\Z_2$
\end{tabular}
\end{aligned}
\label{fm15eq2}
\end{equation}

Consider the Atiyah--Hirzebruch spectral sequence
\[
 \widetilde H_p(K(\Z,4); \Omega_q^{\rm rel}) \Longrightarrow \widetilde\Omega_{p+q}^{\rm rel}(K(\Z,4)).
\]
By Proposition~\ref{prop:CoeffRelBord} and \eqref{fm15eq2}, its $E^2$-page in the range $p+q\leq 11$ is
\[
\begin{tikzpicture}[x=1.1cm,y=0.9cm,baseline=(current bounding box.center)]
  \draw[->] (-0.3,0) -- (9.7,0) node[right] {$p$};
  \draw[->] (0,-0.3) -- (0,7.7) node[above] {$q$};

  \foreach \p in {0,...,9} {
    \draw (\p,0.06) -- (\p,-0.06) node[below] {\scriptsize $\p$};
  }
  \foreach \q in {0,...,7} {
    \draw (0.06,\q) -- (-0.06,\q) node[left] {\scriptsize $\q$};
  }

  \draw[densely dotted,gray] (9,1) -- (4,6);
  
  \ssentry{4}{2}{\Z}
  \ssentry{4}{3}{\Z_2}
  \ssentry{4}{4}{\Z \oplus \Z_2}
  \ssentry{4}{6}{\Z \oplus \Z}
  \ssentry{4}{7}{?}
  
  \ssentry{6}{2}{\Z_2}
  \ssentry{6}{3}{\Z_2}
  \ssentry{6}{4}{\Z_2 \oplus \Z_2}
  
  \ssentry{7}{3}{\Z_2}
  \ssentry{7}{4}{\Z_2}

  \ssentry{8}{2}{\Z \oplus \Z_3}
   \ssentry{8}{3}{\Z_2}

  \ssdiff{8}{2}{6}{3}
  \ssdiff{8}{3}{6}{4}
  
\end{tikzpicture}
\]

There are only two possible differentials involving the groups $E^r_{p,q}$ with $p+q=10$, namely $d^2_{8,2}$ and $d^2_{8,3}$. These will turn out to be zero.

Elements in $\widetilde\Omega_{10}^{\rm rel}(K(\Z,4))$ are represented by compact $10$-manifolds $X$ with boundary, a class $\alpha\in H^4(X;\Z)$, a spin\textsuperscript{c} structure on $X$, and a trivialization of the determinant line bundle $L|_{\partial X}$ over the boundary. In particular,
\[
 c_1(L) \in H^2(X,\partial X;\Z).
\]
We define a homomorphism

\begin{equation}\label{eq:Phi10}
 \Phi\colon \widetilde\Omega_{10}^{\rm rel}(K(\Z,4)) \longra \Z\oplus \Z\oplus\Z
 \end{equation}
by
\[
 [X,\alpha] \longmapsto \bigl( \bigl\langle c_1^3 \alpha,[X,\partial X] \bigr\rangle,
 \tfrac12\bigl\langle c_1q_1 \alpha,[X, \partial X] \bigr\rangle , \bigl\langle c_1 \alpha^2,[X,\partial X] \bigr\rangle\bigr),
\]
where we recall that $c_1q_1$ is even.

\begin{lem}
$\Phi$ maps the subgroup\/ $E^2_{4,6}=E^\infty_{4,6} \subset \widetilde\Omega_{10}^{\rm rel}(K(\Z,4))$ isomorphically onto the subgroup\/ $2\Z\oplus 12\Z\oplus 0$.
\end{lem}

\begin{proof}
Using $\widetilde{H}_4(K(\Z,4);\Z)\cong\Z$, $a \mapsto \langle \iota_4,a\rangle$ and the isomorphism $\Omega_6^{\rm rel}\cong\Z\oplus\Z$ from \eqref{eqn:Omega6ISO}, we have
\[
 E^2_{4,6} = \widetilde{H}_4(K(\Z,4); \Omega_6^{\rm rel}) \cong \Z\oplus \Z.
\]
Observe that $\Phi$ is an extension of this isomorphism defined on $E^2_{4,6}=E^\infty_{4,6}$ to $\widetilde\Omega_{10}^{\rm rel}(K(\Z,4))$.
\end{proof}

\begin{lem}
\label{lem:Phi6in10}
The homomorphism\/ $\Phi$ is onto.
\end{lem}

\begin{proof}
We define three elements of $\widetilde\Omega_{10}^{\rm rel}(K(\Z,4))$ and compute their values of $\Phi$, which will obviously span $\Z\oplus\Z\oplus\Z$.
\smallskip

\noindent
\textbf{(a)}
Let $B$ be the unit $3$-sphere bundle of the complex rank-$2$ vector bundle
\[
 \xi=\mathcal O(1)\oplus \underline \C \xrightarrow{\;\pi\;} \mathbb{CP}^3,
\]
and let $\pi\colon B\to \mathbb{CP}^3$ be the projection. Since the Euler class of $\xi$ vanishes, the Gysin sequence gives
\[
 H^*(B;\Z) = \Z[z,x]/(z^4, x^2),\qquad |z|=2,\quad |x|=3,
\]
where $z=\pi^*c_1(\mathcal O(1))$ and $x$ is chosen so that $\pi_!(x)=1$.
In particular, $H^9(B;\Z)\cong\Z$ is generated by $xz^3$, which we will use to evaluate $\langle -, [B]\rangle$.
Moreover,
\[
 TB \cong \pi^*(T\mathbb{CP}^3)\oplus T^{\rm vert},\qquad T^{\rm vert}\oplus\underline\R = \pi^*(\xi).
\]
In particular,
\[
w_2(TB)=\pi^*w_2(T\mathbb{CP}^3)+\pi^*w_2(\xi)=\rho_2(z),
\]
since $w_2(T\mathbb{CP}^3)=\rho_2(c_1(T\mathbb{CP}^3))=0$. 
Thus $B$ admits a spin\textsuperscript{c} structure whose characteristic class is $c_1=z$. Similarly,
\[
p_1(TB)
=\pi^*p_1(T\mathbb{CP}^3)+\pi^*p_1(\xi)
=4z^2+z^2
=5z^2.
\]

We thus compute
\begin{align*}
c_1^3 x &= z^3x,\\
c_1q_1 x &= \frac12 c_1(p_1-c_1^2)x= 2z^3x.
\end{align*}
Let $\sigma \in H^1(S^1;\Z)$ be the generator.
For $[B\times S^1,x\times \sigma]\in \widetilde\Omega_{10}^{\rm rel}(K(\Z,4))$ one easily checks that
\[
 \Phi([B\times S^1,x\times \sigma])=(1,1,0).
\]

\noindent
\textbf{(b)}
Let $\eta \to S^4$ be a rank-$2$ complex vector bundle with
\[
c_2(\eta)=s\in H^4(S^4;\Z)
\]
being the generator of $S^4$.
Choose a Hermitian metric on $\eta$, and let $\mathfrak{su}(\eta)$ be the rank-$3$ real vector bundle of traceless skew-Hermitian endomorphisms of $\eta$.
Define the rank-$4$ real vector bundle
\[
 \xi = \underline\R\oplus \mathfrak{su}(\eta) \longra S^4.
\]
Since $\xi$ contains a trivial line bundle, $e(\xi)=0$. Moreover,
\[
 p_1(\xi) = -c_2(\xi\otimes \C) = -c_2(\End_\C(\eta)) = -4s.
\]
Let $P\subset \xi$ be the unit sphere bundle, which is a $3$-sphere bundle with projection $\pi\colon P\to S^4$.
By the Gysin sequence,
\[
 H^*(P;\Z) = \Z[a,x] / (a^2, x^2),\qquad |x|=3
\]
where $a=\pi^*(s)$ and $x$ is chosen so that $\pi_!(x) = 1$.
In particular, $H^7(P;\Z)\cong\Z$ is generated by $ax$, which we will use to evaluate $\langle -, [P]\rangle$.
As $w_2(TP)\in H^2(P;\Z_2)=0$, $P$ is $\Spin$.
From $TP\oplus\underline\R \cong \pi^*(TS^4 \oplus \xi)$ we find
\[
 p_1(TP) = \pi^*p_1(TS^4) + \pi^*p_1(\xi) = -4a.
\]

Let $D^2$ be the unit disk, which has a unique spin\textsuperscript{c} structure.
Its determinant line bundle $L\to D^2$ is trivial, but we choose a boundary trivialization
\[
\tau\colon L|_{S^1} \overset{\cong}{\longra} S^1\times \C
\]
such that the relative Chern class
\[
c_1(L,\tau)=t\in H^2(D^2,S^1;\Z)
\]
is a generator. In particular, $t^2=0$.

Now define
\[
C=P\times D^2.
\]
We equip $C$ with the product spin\textsuperscript{c} structure: the $\Spin$ structure on $P$ together with the chosen spin\textsuperscript{c} structure on $D^2$.
Its determinant line bundle is pulled back from $D^2$ which is trivialized over $\partial C=P\times S^1$, hence has characteristic class $1\times c_1(L,\tau)$.

Finally, we take the degree-$3$ class $x$, viewed as a class in $C$ via pullback.
We compute
\begin{align*}
 c_1^3x &= t^3x=0\\
 c_1q_1x &= t\frac{p_1 - t^2}{2}x\\
 &= \frac12 t(-4a)x = -2tax.
\end{align*}
Let $\sigma \in H^1(S^1;\Z)$ be the generator.
For $[C\times S^1,x\times \sigma] \in \widetilde\Omega_{10}^{\rm rel}(K(\Z,4))$ one easily checks that
\[
 \Phi([C\times S^1,x\times \sigma])=(0,-1,0).
\]

\noindent
\textbf{(c)}
Finally we let $M=\mathbb{H}P^2\times D^2$, with spin\textsuperscript{c} structure coming from the disk; in particular its relative Chern class is $c_1(M)=1\times t$, where $t\in H^2(D^2,S^1;\Z)$ is a generator. Let $\alpha = y\times 1\in H^4(M;\Z)=H^4(\H P^2 \times D^2;\Z)$ where $y\in H^4(\H P^2)\cong \Z$ is a generator. Then we have
\[
\langle c_1 \alpha^2,[M,\partial M] \rangle = \langle y^2 \times t, [\H P^2]\times [D^2,S^1] \rangle =1,
\]
while $c_1^3=0$ and $c_1q_1 \alpha=y^2\times t$ (since here $q_1=p_1/2=y\times 1$). Hence
\[
 \Phi([M,\alpha])=(0,1,1).\qedhere
\]
\end{proof}

\begin{prop}\label{prop:Phi10}
The homomorphism $\Phi\colon \widetilde\Omega_{10}^{\rm rel}(K(\Z,4)) \to \Z\oplus\Z\oplus\Z$ defined in \eqref{eq:Phi10} above is an isomorphism.   
\end{prop}

\begin{proof}
The preceding two lemmas, combined with Proposition~\ref{prop:ReallyUsefulProp}, imply that the differentials $d^2_{8,2}$ and $d^2_{8,3}$ of the AHSS vanish, and that each of the extensions
\[
 \Z\oplus\Z = F_4\widetilde\Omega_{10} \underset{\Z_2\oplus\Z_2}{\subset} F_6\widetilde\Omega_{10} \underset{\Z_2}{\subset} F_7\widetilde\Omega_{10} \underset{\Z\oplus\Z_3}{\subset} F_8\widetilde\Omega_{10}=\widetilde\Omega_{10}^{\rm rel}(K(\Z,4)),
\]
must be non-trivial. This implies the result.
\end{proof}


We conclude this section with some remarks concerning $\widetilde\Omega_{9}^{\rm rel}(K(\Z,3))$ and an alternative proof of 
Theorem~\ref{thm:Thom} when $X$ is $9$-dimensional.  These remarks reflect part of our initial route of exploration.

Similarly to \eqref{eq:Phi10}, we define the homomorphism
\begin{equation}\label{eq:Phi9}
\Phi^9 \colon \widetilde\Omega_9^{\rm rel}(K(\Z,3)) \longra \Z\oplus \Z,
 \quad
 [X,\alpha] \longmapsto \left( \bigl\langle c_1^3 \alpha,[X,\partial X] \bigr\rangle,
 \frac12\bigl\langle c_1q_1 \alpha,[X, \partial X] \bigr\rangle \right),
\end{equation}
where we recall that $c_1q_1$ is even.
The proof of the following proposition is analogous to the proof of Proposition~\ref{prop:Phi10}, and we leave the details to the interested reader.

\begin{prop} \label{prop:Phi9}
The homomorphism $\Phi^9 \colon \widetilde\Omega_9^{\rm rel}(K(\Z,3)) \to \Z\oplus \Z$ is an isomorphism.
\qed
\end{prop}

Proposition~\ref{prop:Phi9} can be used to prove a 9-dimensional version of Theorem~\ref{thm:ObsVanish}, namely that $\Sq^4\Sq^2(\alpha)=0$ for any $\alpha\in H^3(X;\Z)$ when $X$ is a closed torsion-spin\textsuperscript{c} $9$-manifold. This feeds into a proof of Theorem~\ref{thm:Thom} for $9$-dimensional manifolds which does not involve Theorem~\ref{thm:ObsVanish}.


\section{Proof of Theorem~\ref{thm:ObsVanish}}
\label{s:proofs}


We first examine the edge homomorphism 
 \[
 \widetilde\Omega_{10}^{\Spin}(K(\Z,4)) \twoheadrightarrow E^\infty_{10,0} \subset E^2_{10,0} = \widetilde H_{10}(K(\Z,4) ; \Omega_0^{\Spin}) \cong \widetilde H_{10}(K(\Z,4) ; \Z)
\]
in the Atiyah-Hirzebruch spectral sequence converging to $\widetilde\Omega_*^{\Spin}(K(\Z,4))$. 

According to \cite[\S 15.1.2]{JoUp}, the $E^3$-page of this spectral sequence looks as follows for $p+q\le10$:

\noindent
\adjustbox{max width=\textwidth}{%
\begin{tikzpicture}[x=1.1cm,y=0.9cm,baseline=(current bounding box.center)]

  \begin{scope}[yshift=-0.5cm]
  \draw[->] (-0.3,0) -- (10.7,0) node[right] {$p$};
  \foreach \p in {0,...,10} {
    \draw (\p,0.06) -- (\p,-0.06) node[below] {\scriptsize $\p$};
  }
  \end{scope}

  \begin{scope}[xshift=-0.5cm]
  \draw[->] (0,-0.3) -- (0,4.7) node[above] {$q$};
  \foreach \q in {0,...,4} {
    \draw (0.06,\q) -- (-0.06,\q) node[left] {\scriptsize $\q$};
  }
  \end{scope}

  \draw[densely dotted,gray] (9,1) -- (6,4);
  
  \ssentry{4}{0}{\Z}
  \ssentry{4}{4}{\Z}
  
  \ssentry{6}{2}{\Z_2}
  \ssentry{6}{4}{\Z_2}
  
  \ssentry{7}{1}{\Z_2}
  \ssentry{7}{2}{\Z_2}

  \ssentry{8}{0}{\Z\oplus\Z_3}
  \ssentry{8}{1}{\Z_2}
  \ssentry{8}{2}{\Z_2}

  \ssentry{10}{0}{\Z_2^2}

   \ssdiff{10}{0}{7}{2}
  \end{tikzpicture}
}
Then according to \cite[Lemma 15.2]{JoUp}, each of the generators $\epsilon_{10}',\epsilon_4\epsilon_6'\in E^3_{10,0}\cong\Z_2^2$ has the same nonzero image under the depicted differential $d^3_{10,0}\colon E^3_{10,0}\to E^3_{7,2}$. It follows that
\[
E^\infty_{10,0} = \ker d^3_{10,0} \cong\Z_2 \langle \epsilon_{10}'+\epsilon_4\epsilon_6'\rangle.
\]
These generators of $E^3_{10,0} \cong E^2_{10,0} = \widetilde{H}_{10}(K(\Z,4);\Z)$ by definition satisfy
\[
\langle \Sq^4\Sq^2(\iota_4), \epsilon_{10}'\rangle=1,\quad \langle \Sq^4\Sq^2(\iota_4),\epsilon_4\epsilon_{6}'\rangle=0,
\]
\[
\langle \iota_4 \Sq^2(\iota_4), \epsilon_{10}'\rangle=0, \quad \langle \iota_4 \Sq^2(\iota_4), \epsilon_4\epsilon_6'\rangle = 1.
\]
It follows that 
\[
\langle \Sq^4\Sq^2(\iota_4) + \iota_4 \Sq^2(\iota_4), \epsilon_{10}'+\epsilon_4\epsilon_6'\rangle=0,
\]
so that $\Sq^4\Sq^2(\iota_4) + \iota_4 \Sq^2(\iota_4)$ evaluates trivially on the image of the edge homomorphism. In other words, $\Psi_{10}^{\Spin}$ is identically zero.

\begin{rem}
This also follows from a direct application of \cite[Corollary 1.2]{LandweberStong}, which implies that for $[X,\alpha]\in\widetilde\Omega^\Spin_{10}(K(\Z,4))$ one has
\[
\langle \alpha \Sq^2(\alpha),[X]\rangle = \langle \alpha \Sq^2(v_4),[X]\rangle = \langle v_4 \Sq^2(\alpha),[X]\rangle = \langle \Sq^4\Sq^2(\alpha),[X]\rangle,
\]
so that $\Psi^{\Spin}_{10}$ vanishes. Here the first equality is by \cite[Proposition 1.1]{LandweberStong}, the second equality by symmetry of the Landweber--Stong bilinear form, and the third by definition of the Wu class $v_4$.
\end{rem}

Consider the diagram with exact row
\[
\begin{tikzcd}
 & \widetilde\Omega_{10}^{\Spin^t}(K(\Z,4))\arrow[d,"\rho"] \arrow[dr,"j\circ\rho"] \\
 \widetilde\Omega_{10}^{\Spin}(K(\Z,4))\arrow[r,"i"]\arrow[dr,"\Psi^\Spin"'] & \widetilde\Omega_{10}^{\Spin^c}(K(\Z,4))\arrow[r,"j"]\arrow[d,"\Psi^{\Spin^c}"] & \widetilde\Omega_{10}^{\rm rel}(K(\Z,4))\\
 & \Z_2 &&
\end{tikzcd}
\]

Observe that the isomorphism $\Phi:\widetilde\Omega_{10}^{\rm rel}(K(\Z,4))\to\Z^3$ vanishes on the image of $j\circ\rho$, since each of $c_1^3\alpha$, $c_1q_1\alpha$, and $c_1\alpha^2$ is a torsion element of the torsion-free group $H^{10}(X;\Z)$. Theorem~\ref{thm:ObsVanish} now follows from a diagram chase.

\appendix

\section{Useful algebraic lemma about filtrations}

This appendix proves Proposition~\ref{prop:ReallyUsefulProp}, which yields a convenient criterion to show that all differentials in a spectral sequence vanish and that all extension problems are non-trivial.

Write $A_{\rm tor}$ for the torsion subgroup of an abelian group $A$ consisting of all elements of finite order. The rank of $A$ is denoted $\operatorname{rk}(A)=\dim_{\mathbb Q} A\otimes\mathbb Q$.

\begin{lem}
\label{lemmaA}
Consider a short exact sequence
\[
 0 \longrightarrow A \overset{f}{\longrightarrow} B \overset{g}{\longrightarrow} C \longrightarrow 0
\]
of finitely generated abelian groups. Then
\[
 \operatorname{rk}(B) = \operatorname{rk}(A) + \operatorname{rk}(C)
\]
and
\[
 |B_{\rm tor}| \le |A_{\rm tor}|\cdot |C_{\rm tor}|.
\]
Moreover, if $A$ is finite, then
\[
 |B_{\rm tor}| = |A_{\rm tor}|\cdot |C_{\rm tor}|.
\]
\end{lem}

\begin{proof}
Tensoring the short exact sequence by $\mathbb Q$ yields a short exact sequence of vector spaces
\[
 0 \longrightarrow A\otimes\mathbb Q \longrightarrow B\otimes\mathbb Q \longrightarrow C\otimes\mathbb Q \longrightarrow 0,
\]
hence
\[
 \operatorname{rk}(B) = \dim_{\mathbb Q} B\otimes\mathbb Q = \dim_{\mathbb Q} A\otimes\mathbb Q + \dim_{\mathbb Q} C\otimes\mathbb Q = \operatorname{rk}(A) + \operatorname{rk}(C).
\]

There are induced maps $f_{\rm tor}\colon A_{\rm tor}\to B_{\rm tor}$ and $g_{\rm tor}\colon B_{\rm tor} \to C_{\rm tor}$ between the torsion subgroups. As a restriction of an injective map, $f_{\rm tor}$ is still injective. Moreover, $g_{\rm tor}(b)=0$ for $b \in B_{\rm tor}$ implies $b=f(a)$. If $nb=0$, then $f(na)=0$ so $a \in A_{\rm tor}$. In general, $g_{\rm tor}$ need not be surjective, but it is if $A=Ker(g)$ is finite: any $c\in C_{\rm tor}$ has a preimage $c=g(b)$ and if $nc=0$ then $g(nb)=0$ so $nb=f(a)$ and $|A|a=0$, so $n|A|b=0$, meaning that $b\in B_{\rm tor}$.

We thus have a short exact sequence of torsion subgroups
\[
 0 \longrightarrow A_{\rm tor} \overset{f_{\rm tor}}{\longrightarrow} B_{\rm tor} \overset{g_{\rm tor}}{\longrightarrow} \operatorname{Im}(g_{\rm tor}) \longrightarrow 0,
\]
where $\operatorname{Im}(g_{\rm tor})=C_{tor}$ if $A$ is finite.
Since these are all finite groups, counting the number of elements gives
\[
 |B_{\rm tor}| = |A_{\rm tor}|\cdot |\operatorname{Im}(g_{\rm tor})| \le |A_{\rm tor}|\cdot|C_{\rm tor}|,
\]
where the last inequality is an equality if $A$ is finite.
\end{proof}

\begin{lem}
\label{lemmaB}
Let $B, C$ be finitely generated abelian groups with $\operatorname{rk}(B)=\operatorname{rk}(C)$ and $|B_{\rm tor}|\le |C_{\rm tor}|$.
Then any surjective homomorphism
\[
 g\colon B\longrightarrow C
\]
is an isomorphism. In this case, $|B_{\rm tor}|=|C_{\rm tor}|$.
\end{lem}

\begin{proof}
Letting $A=\operatorname{Ker}(g)$ gives a short exact sequence
\[
 0 \longrightarrow A \longrightarrow B \longrightarrow C \longrightarrow 0
\]
of finitely generated abelian groups. By Lemma~\ref{lemmaA}
\[
 \operatorname{rk}(A)=\operatorname{rk}(B) - \operatorname{rk}(C) = 0,
\]
so $A$ is finite and $A=A_{\rm tor}$.
Then Lemma~\ref{lemmaA} implies $|B_{\rm tor}|=|A_{\rm tor}|\cdot|C_{\rm tor}|$.
The assumption $|B_{\rm tor}|\le |C_{\rm tor}|$ gives $|A_{\rm tor}|\le 1$, hence $A=A_{\rm tor}=\{1\}$ is trivial.
\end{proof}

\begin{prop}
\label{prop:ReallyUsefulProp}
Let
\[
 A_0 \subset A_1 \subset \cdots \subset A_k
\]
be a filtration by finitely generated abelian groups, and let
\[
 f\colon A_k \longrightarrow \mathbb Z^n
\]
be a surjective homomorphism whose restriction to $A_0$ is injective.
Set
\[
 L=f(A_0) \subset \mathbb Z^n
\]
and write
\[
 \mathbb Z^n / L \cong \mathbb Z^{n - \operatorname{rk}(L)} \oplus \mathbb Z/d_1 \oplus \cdots \oplus\mathbb Z/d_s.
\]
If
\[
 \sum_{j=1}^k\operatorname{rk}(A_j/A_{j-1}) = n - \operatorname{rk}(L) \quad\text{and}\quad \prod_{j=1}^k |(A_j/A_{j-1})_{\rm tor}| \le \prod_{i=1}^s d_i,
\]
then
\[
 f\colon A_k \longrightarrow \mathbb Z^n
\]
is an isomorphism. In this case, $\prod_{j=1}^k |(A_j/A_{j-1})_{\rm tor}| = \prod_{i=1}^s d_i$.
\end{prop}

\begin{proof}
By inductively applying Lemma~\ref{lemmaA} to the filtration, we obtain
\[
 \operatorname{rk}(A_k/A_0) = \sum_{j=1}^k\operatorname{rk}(A_j/A_{j-1})
\]
and
\[
 |(A_k/A_0)_{\rm tors}| \le \prod_{j=1}^k |(A_j/A_{j-1})_{\rm tor}|.
\]
The map $f$ induces a surjective map
\[
 \bar f\colon A_k / A_0 \longrightarrow \mathbb Z^n / L.
\]
By assumption,
\[
 \operatorname{rk}(A_k/A_0) = \sum_{j=1}^k\operatorname{rk}(A_j/A_{j-1}) = n-\operatorname{rk}(L) = \operatorname{rk}(\mathbb Z^n / L)
\]
and
\[
 |(A_k/A_0)_{\rm tor}| \le \prod_{j=1}^k |(A_j/A_{j-1})_{\rm tor}| \le d_1\cdots d_s = |(\mathbb Z^n / L)_{\rm tor}|.
\]

Lemma~\ref{lemmaB} implies that $\bar f$ is bijective, so $Ker(\bar f)=0$, and the above inequalities are strict.
Now if $f(x)=0$ for $x\in A_k$ then $\bar f(x + A_0)=0$, thus $x \in A_0$ by the injectivity of $\bar f$. However $f$ is injective on $A_0$ by assumption, so $f(x)=0$ and $x\in A_0$ imply $x=0$. It follows that $f$ is injective.
\end{proof}

\end{document}